\documentclass[a4paper,10pt]{article}
\usepackage{amssymb}
\usepackage{amsmath}
\usepackage{amsthm}
\usepackage{enumitem}
\usepackage{xcolor}
\usepackage{hyperref}
\usepackage{tikz}
\usepackage{todonotes}
\usepackage{graphicx}

\usetikzlibrary{calc}
\usetikzlibrary{shapes.geometric}
\usetikzlibrary{decorations.pathreplacing}
\hypersetup{
	colorlinks,
	linkcolor={red!60!black},
	citecolor={green!60!black},
	urlcolor={blue!60!black}
}

\usepackage{geometry}
\newtheorem{Theorem} {Theorem} [section]
\newtheorem{Proposition} [Theorem] {Proposition}
\newtheorem{Lemma} [Theorem] {Lemma}
\newtheorem{Corollary} [Theorem] {Corollary}
\newtheorem{Remark} [Theorem] {Remark}

\newtheorem{Example} [Theorem] {Example}
\newtheorem{Conjecture} [Theorem] {Conjecture}
\newtheorem{Problem} [Theorem] {Problem}

\newcommand{\Ef}{{\mathbb E}}
\newcommand{\Ff}{{\mathbb F}}
\newcommand{\Rf}{{\mathbb R}}
\newcommand{\Zf}{{\mathbb Z}}

\newcommand{\cC}{{\mathcal C}}
\newcommand{\cD}{{\mathcal D}}

\newcommand{\cF}{{\mathcal F}}
\newcommand{\cJ}{{\mathcal J}}
\newcommand{\cM}{{\mathcal M}}
\newcommand{\cO}{{\mathcal O}}
\newcommand{\cP}{{\mathcal P}}

\newcommand{\cY}{{\mathcal Y}}

\newcommand{\rk}{\mathrm{rk}}
\renewcommand{\Im}{\mathrm{Im}}
\newcommand{\Ker}{\mathrm{Ker}}
\newcommand{\Var}{\mathrm{Var}}
\newcommand{\Tr}{\mathrm{Tr}}
\newcommand{\tr}{\mathrm{tr}}
\newcommand{\codim}{\mathrm{codim}}
\newcommand{\gauss}[2]{\genfrac{[}{]}{0pt}{}{#1}{#2}}
\newcommand{\<}{\langle}
\renewcommand{\>}{\rangle} 
\newcommand{\restrictedto}[1]{{\big|_#1}}
\newcommand{\eps}{\varepsilon}
\renewcommand{\Re}{\mathrm{Re}}

\newcommand{\CLdiagram}[4]{%
  \begin{tikzpicture}[x=3.45mm,y=12.5mm,
    cl edge/.style={draw=black!24,line width=.26pt},
    cl selected/.style={draw=black!90,line width=.62pt,line cap=round},
    cl mark/.style={inner sep=0pt,outer sep=0pt,line width=.65pt},
    cl dot/.style={cl mark,circle,draw=black,fill=black,minimum size=3.8pt},
    cl square/.style={cl mark,rectangle,draw=black,fill=white,minimum size=4.2pt},
    cl triangle/.style={cl mark,regular polygon,regular polygon sides=3,
      draw=black,fill=white,minimum size=6.4pt}]
    \foreach \id [count=\slot from 0] in {#1}
      \coordinate (p\id) at ({1.25+2.25*\slot},0);
    \foreach \id [count=\slot from 0] in {#2}
      \coordinate (l\id) at (\slot,1);
    \foreach \id [count=\slot from 0] in {#3}
      \coordinate (h\id) at ({1.25+2.25*\slot},2);

    \foreach \id/\points/\planes in {%
      1/{1,2,3}/{1,2,3}, 2/{1,4,5}/{1,4,6}, 3/{1,6,7}/{1,5,7},%
      4/{1,8,9}/{2,4,5}, 5/{1,10,11}/{2,6,7}, 6/{1,12,13}/{3,4,7},%
      7/{1,14,15}/{3,5,6}, 8/{2,4,6}/{1,8,12}, 9/{2,8,10}/{2,8,10},%
      10/{2,12,14}/{3,8,13}, 11/{3,4,7}/{1,9,14}, 12/{3,8,11}/{2,9,11},%
      13/{3,12,15}/{3,9,15}, 14/{4,8,12}/{4,8,9}, 15/{2,5,7}/{1,10,13},%
      16/{3,5,6}/{1,11,15}, 17/{5,8,13}/{4,10,11}, 18/{5,10,15}/{6,10,15},%
      19/{5,11,14}/{6,11,13}, 20/{6,8,14}/{5,8,11}, 21/{7,8,15}/{5,9,10},%
      22/{2,9,11}/{2,12,13}, 23/{4,9,13}/{4,12,14}, 24/{6,9,15}/{5,12,15},%
      25/{3,9,10}/{2,14,15}, 26/{5,9,12}/{4,13,15}, 27/{7,9,14}/{5,13,14},%
      28/{4,10,14}/{6,8,14}, 29/{6,10,12}/{7,8,15}, 30/{4,11,15}/{6,9,12},%
      31/{7,11,12}/{7,9,13}, 32/{2,13,15}/{3,10,12}, 33/{6,11,13}/{7,11,12},%
      34/{7,10,13}/{7,10,14}, 35/{3,13,14}/{3,11,14}} {
      \foreach \p in \points \draw[cl edge] (p\p) -- (l\id);
      \foreach \h in \planes \draw[cl edge] (l\id) -- (h\h);
    }
    \foreach \id in {1,...,15} {
      \fill[black!55] (p\id) circle[radius=.85pt];
      \fill[black!55] (h\id) circle[radius=.85pt];
    }
    \foreach \id in {1,...,35} \fill[black!55] (l\id) circle[radius=.85pt];
    #4
    \foreach \rank/\word in {0/Points,1/Lines,2/Planes}
      \node[anchor=east,inner sep=0pt,font=\footnotesize] at (-1.1,\rank) {\word};
  \end{tikzpicture}%
}
\newcommand{\CLfan}[2]{\foreach \id in {#2} \draw[cl selected] (#1) -- (l\id);}
\newcommand{\CLmarks}[2]{\foreach \id in {#2} \node[#1] at (l\id) {};}
\newcommand{\CLendpoint}[4]{%
  \node[#1] at (#2) {};
  \node[#3=4pt,inner sep=.5pt,font=\small] at (#2) {$#4$};}
\newcommand{\CLdegreeone}{%
  \CLdiagram%
    {8,2,1,14,4,12,7,11,5,3,10,6,15,9,13}%
    {10,9,14,1,4,2,7,3,5,6,20,8,15,12,28,21,11,19,31,22,17,27,30,32,35,13,29,26,16,18,25,24,34,23,33}%
    {8,2,1,3,5,4,6,9,13,10,7,11,15,14,12}%
    {%
    \CLfan{p1}{1,2,3,4,5,6,7}
    \CLfan{h15}{13,16,18,24,25,26,29}
    \CLmarks{cl dot}{1,2,3,4,5,6,7}
    \CLmarks{cl square}{13,16,18,24,25,26,29}
    \CLendpoint{cl dot}{p1}{below}{P}
    \CLendpoint{cl square}{h15}{above}{H}
    }%
}
\newcommand{\CLdegreetwo}{%
  \CLdiagram%
    {12,3,1,2,15,7,5,4,8,6,14,11,9,10,13}%
    {13,10,6,7,4,5,1,2,3,11,15,16,8,31,21,12,26,29,14,9,20,30,32,25,18,35,17,24,22,23,27,19,28,34,33}%
    {3,9,2,4,1,5,7,15,8,6,13,10,12,11,14}%
    {%
    \CLfan{p1}{1,2,3,4,5,6,7}
    \CLfan{h1}{1,2,3,8,11,15,16}
    \CLfan{p8}{9,14,20}
    \CLfan{h8}{9,14,20}
    \CLfan{p9}{22,23,24}
    \CLfan{h12}{22,23,24}
    \CLmarks{cl dot}{1,2,3,4,5,6,7,8,11,15,16}
    \CLmarks{cl square}{9,14,20}
    \CLmarks{cl triangle}{22,23,24}
    \CLendpoint{cl dot}{p1}{below}{P}
    \CLendpoint{cl dot}{h1}{above}{H}
    \CLendpoint{cl square}{p8}{below}{P_1}
    \CLendpoint{cl square}{h8}{above}{H_1}
    \CLendpoint{cl triangle}{p9}{below}{P_2}
    \CLendpoint{cl triangle}{h12}{above}{H_2}
    }%
}

\newcommand{\GrassmannDecomposition}[1][]{%
  \begin{tikzpicture}[
    every node/.style={font=\small, inner sep=0pt, outer sep=0pt},
    dimension/.style={font=\fontsize{6.5}{8}\selectfont},
    box/.style={draw=black!75, line width=.45pt, rounded corners=8pt},
    D edge/.style={draw=blue!55!black, line width=.80pt,
                   dash pattern=on 3.4pt off 1.8pt, line join=round},
    C edge/.style={draw=red!62!black, line width=.80pt, line join=round}
  ]
    \draw[box, draw=black, rounded corners=5pt]
      (-4.30,-2.22) rectangle (4.30,2.22);
    \node[anchor=west] at (-4.10,1.98) {$V$};
    \node[dimension, anchor=west] at (-4.10,-1.97) {$2k$-space};

    \foreach \x in {-2.22,2.22} {
      \begin{scope}[xshift=\x cm]
        \draw[box, fill=black!4]
          (-1.67,-1.73) rectangle (1.67,1.73);
        \foreach \y in {-.74,.74}
          \draw[draw=black!70, fill=white, line width=.45pt]
            (0,\y) ellipse[x radius=1.08cm, y radius=.45cm];
      \end{scope}
    }

    #1 

    \foreach \x/\parentLabel/\upperLabel/\lowerLabel in
      {-2.22/A_0/A_1/A_2, 2.22/W/W_1/W_2} {
      \begin{scope}[xshift=\x cm]
        \node[anchor=west] at (-1.48,1.52) {$\parentLabel$};
        \node[dimension, anchor=west] at (-1.48,-1.54) {$k$-space};

        \foreach \y/\nameLabel/\sizeLabel in
          {.74/\upperLabel/a, -.74/\lowerLabel/{(k{-}a)}} {
          \node[anchor=south, yshift=1.4pt] at (0,\y)
            {$\vphantom{A_0}\nameLabel$};
          \node[dimension, anchor=north, yshift=-2.6pt] at (0,\y)
            {$\vphantom{(k{-}a)}\sizeLabel$-space};
        }
        \node at (0,0) {$\oplus$};
      \end{scope}
    }
    \node at (0,0) {$\oplus$};
  \end{tikzpicture}%
}

\newcommand{\GrassmannCD}{%
  \draw[D edge]
    (-3.59,.75)
    .. controls (-3.59,1.34) and (-2.96,1.53) .. (-2.24,1.53)
    .. controls (-.67,1.53) and (.77,-.13) .. (2.24,-.13)
    .. controls (3.16,-.13) and (3.62,-.26) .. (3.62,-.75)
    .. controls (3.62,-1.17) and (3.21,-1.36) .. (2.27,-1.36)
    .. controls (.30,-1.36) and (-.95,-1.04) .. (-1.56,-.71)
    .. controls (-1.96,-.49) and (-2.10,-.19) .. (-2.65,-.13)
    .. controls (-3.20,-.10) and (-3.59,.27) .. (-3.59,.75) -- cycle;

  \draw[C edge]
    (-3.42,.75)
    .. controls (-3.42,1.14) and (-2.94,1.34) .. (-2.25,1.34)
    .. controls (-.88,1.34) and (.33,.13) .. (1.34,-.22)
    .. controls (1.70,-.35) and (1.90,-.41) .. (1.90,-.55)
    .. controls (1.90,-.70) and (1.65,-.72) .. (1.45,-.78)
    .. controls (1.22,-.85) and (1.04,-1.01) .. (.84,-1.01)
    .. controls (.44,-1.01) and (-.58,-.26) .. (-1.56,.07)
    .. controls (-1.88,.18) and (-2.17,.18) .. (-2.42,.18)
    .. controls (-3.00,.18) and (-3.42,.38) .. (-3.42,.75) -- cycle;

  \draw[C edge] (-1.90,-1.97) -- ++(.46,0)
    node[right=2mm] {$C$\enspace{\fontsize{6.5}{8}\selectfont $(k{-}d)$-space}};
  \draw[D edge] (1.12,-1.97) -- ++(.46,0)
    node[right=2mm] {$D$\enspace{\fontsize{6.5}{8}\selectfont $(k{+}d)$-space}};
}

\title{The Structure of Low Degree Boolean Functions on Grassmann Graphs}
\author{\renewcommand\thefootnote{\alph{footnote}}
Yuval Filmus\footnotemark[1] \and
\renewcommand\thefootnote{\alph{footnote}}
Ferdinand Ihringer\footnotemark[2]}

\date{07 Dec 2026}

\begin{document}
\maketitle

{\renewcommand\thefootnote{\alph{footnote}}

\footnotetext[1]{The Henry and Marilyn Taub Faculty of Computer Science and the Faculty of Mathematics, Technion -- Israel Institute of Technology, Haifa 3200003, Israel.}

\footnotetext[2]{Dept.~of Mathematics,
Southern University of Science and Technology, Shenzhen, Guangdong, China.
E-mail: {\tt ihringer@sustech.edu.cn}}}

\begin{abstract}
  We study low degree Boolean functions on the Grassmann graph $J_q(n, k)$,
  that is, the graph of $k$-subspaces of $V(n, q)$ ($n \geq 2k$),
  the vector space of dimension $n$ over the field with $q$ elements,
  with two $k$-subspaces $X, Y$ adjacent when $\dim(X \cap Y) = k-1$.

  Our main result is a Nisan-Szegedy-type theorem that describes
  the structure of Boolean degree $d$ functions.
  The key outcome is that Boolean functions on vector spaces behave
  \textit{fundamentally differently} from the classical setting
  of the hypercube.

  As consequences of our Nisan-Szegedy-type theorem,
  we obtain detailed structural results
  on Boolean degree $2$ and small density Boolean degree $d$ functions.
  Furthermore, we also apply the developed machinery to questions
  on intersecting families, design theory, permutation groups,
  and complexity measures.
\end{abstract}


\section{Introduction}

The study of subsets in highly regular structures such as the hypercube $\{0,1\}^n$
by spectral methods is a central topic in mathematics and computer science.
It emerged in the middle of the 20th century motivated by problems in coding
theory, cryptography, design theory and statistics, cf.~\cite{BS1952,BM1959}.
This resulted in the development of \textit{Delsarte theory} in the 1970s in the
wider context of the theory of association schemes \cite{Delsarte1973} and coherent configurations \cite{Higman1975}.
All of this in turn is closely intertwined with problems in \textit{finite group theory}, for example, see \cite{Delsarte1973,Hughes1965}.
In the late 1980s, independently from the just described developments,
with the Kahn-Kalai-Linial (KKL) theorem
\textit{Boolean function analysis} developed.
Its aim is to address various questions in
theoretical computer science \cite{KKL1988}.
We refer to the monograph by O'Donnell on the subject \cite{ODonnell}.

In recent years, in all of these aforementioned areas
finite vector spaces (in contrast to the hypercube $\{0,1\}^n$) emerged as an
important topic of study, for example, in the proof of the $2$-to-$2$ games
conjecture \cite{KMS2023}\footnote{%
Finite vector spaces also seem to feature in OpenAI's claimed proof of the unique games conjecture \cite{UG}.},
with the development of \textit{network coding} \cite{GPSV2018,KK2008},
or in \textit{group recognition problems} \cite{GNP25}.
Our work develops a general structure theory for
low degree Boolean functions in this context.

\subsection{Background}

\paragraph*{The Nisan-Szegedy Theorem}
One of the foundational results in the analysis of Boolean functions
in the classical setting is the Nisan-Szegedy theorem:

\begin{Theorem}[Nisan-Szegedy]
 Suppose that $d \geq 1$. Then there exists a constant $c(d)$ such that
 any Boolean degree $d$ function on the hypercube $\{0,1\}^n$ depends on at most $c(d)$ coordinates.
\end{Theorem}

For instance, a nonconstant Boolean degree $1$ function on
the hypercube is either $x_i$ or $1-x_i$, so it depends on at most $c(1)=1$ coordinate.
The key point is that $c(d)$ does not depend on $n$.
This was shown by Nisan and M.~Szegedy with $c(d) \leq d 2^{d-1}$ \cite{NS}.
Recently, Chiarelli, Hatami and Saks improved this to $c(d) \leq 6.614 \cdot 2^d$ \cite{CHS}.
Later Wellens showed $c(d) \leq 4.394 \cdot 2^d$ \cite{Wellens2022}.
Regarding the lower bound, it is easy to see that a decision tree of depth $d$
has degree $d$ and depends on $2^d-1$ coordinates, so $c(d) = \Theta(2^d)$.
We know $c(d) \geq 1.5 \cdot 2^d - 2$ due to a construction by Carlet and Tarannikov \cite{Tarannikov2000,CT2002}.\footnote{%
Chiarelli, Hatami and Saks rediscovered Tarannikov's construction in \cite{CHS}.
Conversely, Tarannikov et al.~rediscovered the Nisan-Szegedy theorem in \cite{TKB2001}.}
For small $d$, showing $c(1) = 1$ is trivial, $c(2) = 4$ was first shown (implicitly) by
Camion, Carlet, Charpin, and Sendrier \cite{CCCS1991},
and $c(3) = 10$ follows from work by Tarannikov and Kirienko (by computer)
as well as Zverev (without computer) \cite{TK2000,Zverev2008}.
For general $d$, recently a Lean verified proof announced that Tarannikov's
construction is tight \cite{BIMX26}.

In recent years, the Nisan-Szegedy-type theorem has been generalized to various
other structures such as $k$-uniform sets \cite{FI2019a,Filmus2023,FV2023},
multislices \cite{FODW2022}, Hamming graphs \cite{FI2019a,Valyuzhenich2026},
permutations \cite{DFLLV2026}, and perfect matchings \cite{DFLLV2026}.
For the $p$-biased hypercube there exists also a description of
approximately degree $d$ Boolean functions \cite{DFH2024}, a \textit{Kindler-Safra-type theorem} \cite{KS2002}.
Table \ref{tab:overview} paraphrases
some selected results characterizing low degree Boolean functions,
including our new structural result.

\begin{table}[ht]
\centering
\setlength{\tabcolsep}{5pt}
\begin{tabular}{@{\,}lp{6cm}c@{~~~}l@{~~}l}
Structure & Relevant Coordinates  & Density $\Ef(f) {\leq} \frac12$ & Ref. \\
\hline
hypercube $\{ 0, 1\}^n$ & $c(d) = \Theta(2^d)$ & $m 2^{-d}$, $m \in \Zf$ & \cite{CHS,NS} \\[0.2cm]
$k$-sets of $\{ 1, \ldots, n\}$ & {Same $c(d)$ as hypercube if $n-k, k$ large.\newline Constant $c'(d)$ if $\min(n-k, k) \geq 2d$.} & $O_d(k/n)$ & \cite{FI2019a,Filmus2023,FV2023}\\[0.5cm]
$Sym(n)$ & Decision tree of depth $O(d^8)$. & any $m \frac{(n-d)!}{n!}$ & \cite{DFLLV2026} \\[0.2cm]
\begin{tabular}[t]{@{}c@{}}$p$-biased hypercube\\ \footnotesize (approximately degree $d$)\end{tabular} & Integer linear combination of indicators of sets $A$ of size $|A| \leq d$.\newline At most $O_d(p^{-d})$ $A$'s. & $O_d(p + \eps^{1/b(d)})$ & \cite{DFH2024} \\[1.0cm]
Grassmann $J_q(n, k)$ & Integer linear combination of flags $(A, B)$ with $\dim(A)+\codim(B) \leq d$. \newline At most $O_{q,d}(n^{O(1)})$ $(A, B)$'s. & $O_{q,d}(q^{-k})$ & \begin{tabular}[t]{@{}c@{}}Th.~\ref{thm:main}\\(New)\end{tabular}
\end{tabular}
\caption{(Approximately) Boolean degree $d$ functions on some selected domains.}
\label{tab:overview}
\end{table}

Ignoring the $\eps$-term that measures the distance to a Boolean degree $d$ function,
the table illustrates that our main theorem (Theorem \ref{thm:main}) very
closely resembles the $p$-biased hypercube with $p = q^{-k}$ in terms of
the structural description and density.
On the other hand, unlike the $p$-biased hypercube, due to duality
in vector spaces, far more terms can occur in the integer linear combination.
More precisely, for $p = q^{-k}$ and $q$ fixed,
the $p$-biased hypercube uses at most $C q^{kd}$ indicators
which is independent of the dimension $n$.
In contrast, it is easy to see that the Grassmann graph can require at
least $n$ which is clearly not independent of the dimension $n$.
This makes it more similar to the symmetric group or perfect matchings
where the number of relevant coordinates can be very large.
Therefore, we see {\bf unique and new behavior}
that distinguishes the Grassmann graphs from many other settings
for which we have a structural result for low or almost low degree Boolean functions.

\paragraph*{Grassmann Graphs}
With respect to finite vector spaces, an FKN-type theorem \cite{FLM2026},
hypercontractivity results \cite{EKL2023,EKL24}, and exact agreement tests \cite{KP2026} are known.
Our goal here is to develop a general structure theorem for Boolean
degree $d$ functions on finite vector spaces.
These are all relatively recent results.
The degree $1$ case is already quite rich and has a long mathematical
history. This background and the questions asked there heavily
inform our work here, so we will survey it next after introducing
some notation.

Let $\Ff_q$ denote the field with $q$ elements.
Let $V(n, q)$ denote the vector space of dimension $n$ over $\Ff_q$.
Denote the set of $k$-dimensional subspaces of $V(n, q)$ by $\Omega^n_k$.
(We think of $q$ as fixed and often suppress its notation.)
The \textit{Grassmann graph} (or \textit{$q$-Johnson graph})
$J_q(n, k)$ has vertex set $\Omega^n_k$,
two vertices adjacent if their intersection has dimension $k-1$.
This document is concerned with the structure of functions
$f: \Omega^n_k \rightarrow \Rf$ that are (1) \textit{Boolean}, that is,
$f(X) \in \{ 0, 1 \}$ for all $X \in \Omega^n_k$, and (2) have bounded \textit{degree $d$},
that is, they can be described in terms of the $d$-dimensional subspaces $\Omega^n_d$.
See Subsection \ref{subsec:grassmann} for a formal definition.
We call $1$-spaces \textit{points}, $2$-spaces \textit{lines}, $3$-spaces \textit{planes},
$(n-2)$-spaces \textit{colines}, and $(n-1)$-spaces \textit{hyperplanes} (or \textit{copoints}).

\paragraph*{Cameron-Liebler Sets}
The study of Boolean degree $d$ functions on Grassmann graphs has several roots
and is related to a variety of concepts such as \textit{equitable partitions}, \textit{point-pencils}, \textit{completely regular codes}, or \textit{antidesigns}.
For instance, see \cite{FI2019,IhringerSurvey,IhringerBlogPost}.
The concrete study of Boolean degree $1$ functions on $J_q(n, k)$ got initiated
by Cameron and Liebler in 1982 \cite{CL1982}.
An easy application of Block's lemma,
see \cite{Block1967}, shows that a subgroup $G$ of $P\Gamma{}L(n, q)$, $n \geq 4$,
has at least as many orbits on lines as on points.
They suggested the following conjecture
which was settled by themselves for $G$ reducible
and by Bamberg and Penttila for $G$ irreducible \cite{BP2008}.
Call $G$ \textit{reducible} if $G$ fixes
some nontrivial subspace $W$ of $V$, that is,
$W^g = W$ for all $g \in G$, and \textit{irreducible} otherwise.

\begin{Theorem}[Cameron-Liebler \cite{CL1982}; Bamberg-Penttila \cite{BP2008}] \label{thm:CL1}
  Suppose that $n \geq 4$.
  Let $G$ be a subgroup of $P\Gamma{}L(n, q)$, acting naturally on $PG(n-1, q)$,
  with the same number of orbits on points as on lines.
  Then one of the following cases occurs:
  \begin{enumerate}[label=(\roman*)]
   \item $G$ is irreducible and line-transitive;
   \item $G$ is reducible and either
    \begin{enumerate}[label=(\arabic*)]
     \item $G$ fixes a point $P$ and is transitive on the lines through $P$;
     \item $G$ fixes a hyperplane $H$ and is transitive on the lines of $H$;
     \item $G$ fixes a point $P$, a hyperplane $H$, where $P \nleq H$,
          and is transitive on the lines through $P$ and the lines of $H$.
    \end{enumerate}
  \end{enumerate}
\end{Theorem}

\begin{figure}[t]
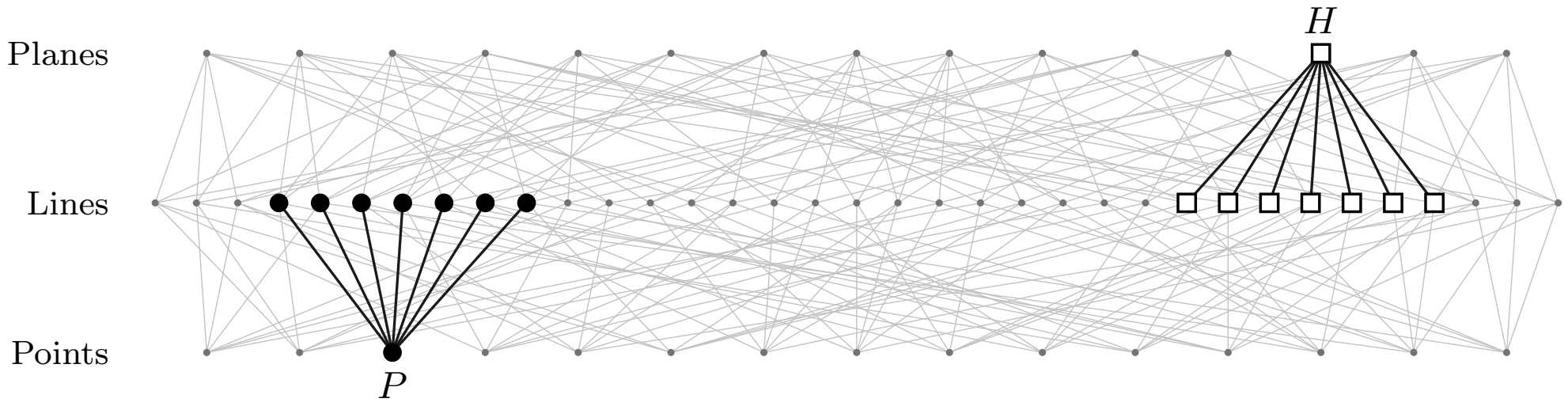

  \centering
  \CLdegreeone
  \caption{The function $[P]+[H]$ in $J_2(4, 2)$.}\label{fig:degree1}
\end{figure}

If equality occurs, then (in our language here) each orbit on lines is a
Boolean degree $1$ function on $J_q(n, 2)$.
(This follows from Block's lemma \cite{Block1967}, see page 50 in \cite{Vanhove}.)
Motivated by this observation,
Cameron and Liebler also suggested that all non-constant degree $1$ examples are \textit{trivial}.
By that we mean that they correspond, up to taking complements,
with either (1) all $k$-subspaces through a fixed point $P$,
(2), dually, all $k$-subspaces in a fixed hyperplane $H$, or (3)
the disjoint union of the previous two examples for $P$ not in $H$.
In the following, we will write for (1), (2), respectively, (3)
\[
 [P], \qquad [H], \qquad \text{ respectively,} \qquad [P]+[H].
\]
Drudge found a counterexample to this conjecture in $J_3(4, 2)$ \cite{Drudge1999}
that could subsequently be extended to a counterexample for all odd $q$ \cite{BD1999}.
Since then a large collection of highly nontrivial families have been
described in $J_q(4, 2)$ \cite{CP2018,CP2019,DeBeule2016,FMX2015,FMRXZ2021,GMP2016,GP2005}.
See the second author's survey paper for more details \cite{IhringerSurvey}.
Boolean degree $1$ functions/families have subsequently
become known as \textit{Cameron-Liebler classes}.

\paragraph*{Structural Results}
While it is impossible to classify Cameron-Liebler classes in $J_q(4, 2)$,
one can show that if they are small, then they are trivial.
The strongest result in the published literature reads as follows.

\begin{Theorem}[Metsch \cite{Metsch2014}] \label{thm:metsch}
  Let $f$ be a Boolean degree $1$ function with $\Ef(f) \leq \frac{q\sqrt[3]{q/2}-2q/3}{q^2+1}$ on $J_q(4, 2)$.
  Then $f$ is one of $0$, $[P]$, $[H]$, $[P]+[H]$.
\end{Theorem}

This has been preceded by various similar results going back to the work by Cameron and Liebler \cite{CL1982}, see also \cite{GS2004,Metsch2010,Metsch2017,Penttila1991}.
There also exist refined conditions on the possible size of the nontrivial
Cameron-Liebler classes by Gavrilyuk and Metsch, see \cite{GM2014}.

There exists a substantial body of literature on Cameron-Liebler classes in $J_q(n, k)$ in general. Already the original work by Cameron and Liebler considered $J_q(n, 2)$.
The study of the balanced case $J_q(2k, k)$ was initiated by Rodgers, Storme, and Vansweevelt \cite{RSV2018}.
The general setting has been investigated
by Blokhuis, De Boeck and D'haeseleer \cite{BDBD2019}
as well as the authors in \cite{FI2019}.
In our terminology and in the context of $J_q(n, k)$,
these are Boolean degree $1$ functions.
Strikingly, despite the large number of examples in $J_q(4, 2)$,
there is no known nontrivial Boolean degree $1$ function
for any $n \geq 2k$ with $(n, k) \neq (4, 2)$ and $k \geq 2$.
Indeed, for $q=2,3,4,5$ we know that all exceptions occur
for $(n, k) = (4, 2)$ as shown by Drudge for $q=2,3$ \cite{Drudge1998},
Gavrilyuk and Mogilnykh for $q=4$ \cite{GM2014a},
and Gavrilyuk and Matkin for $q=5$ \cite{GM2018,Matkin2018}.
Furthermore, the second author did show the following asymptotic result.

\begin{Theorem}[\cite{Ihringer2024}]\label{thm:degree1}
 Fix $q$. Suppose that $n \geq 2k$ and $k \geq 2$.
 There exists a constant $k_0 = k_0(q)$ such that
 every Boolean degree $1$ function $f$ on $J_q(n, k)$ with $n-2k \geq k_0$
 and $\Ef(f) \leq \frac12$ is one of $0$, $[P]$, $[H]$, $[P]+[H]$.
\end{Theorem}

Here $\Ef(f) \leq \frac12$ simply means that $f(X)=1$ for at most
half of all $X \in \Omega^n_k$. This is no loss of generality
as we can always replace $f$ by $1-f$. Similarly,
$n \geq 2k$ is no loss of generality as $J_q(n, k)$
and $J_q(n, n-k)$ are dual to each other.

Prior to the present work, the investigation of the higher
degree problems has been in its infancy.
The $d=2$ case has been studied for small dimensional families in \cite{DBDIM2023}.
Kiermaier, Mannaert, and Wassermann obtained the following divisibility result.

\begin{Theorem}[Kiermaier, Mannaert, and Wassermann, Theorem~4.7 \cite{KMW}] \label{thm:KMWdiv}
 For a Boolean degree $d$ function $f$ on $J_q(n, k)$,
 the number
 \[
  \mathrm{gcd}\left( \gauss{n}{k}, \gauss{n-1}{k-1}, \ldots, \gauss{n-d}{k-d} \right)
 \]
 divides the integer $\Ef(f) \gauss{n}{k}$.
\end{Theorem}
\noindent
Next we discuss our main structural results.

\subsection{New Structural Results}
For a vector space $V$, we write $A \leq V$ if $A$ is a subspace of $V$.
Furthermore, for a subspace $X$ of $V$, we define
\begin{align*}
 [A] := [A](X) := \begin{cases}
			1 & \text{ if $A \leq X$ or $X \leq A$},\\
			0 & \text{ otherwise.}
        \end{cases}
\end{align*}
Note that $[A][B] \neq 0$ precisely if $A \leq B$ or $B \leq A$, that is, if $(A, B)$ is a flag.
We call a flag $(A, B)$ \textit{proper} if neither $\dim(A) = 0$ nor $\codim(B) = 0$.
Otherwise, we call $(A, B)$ \textit{improper}.

\bigskip

\noindent
Our main structural result is as follows.

\begin{Theorem}[Main Structural Result]\label{thm:main}
 Fix $d \geq 1$. Suppose that $n \geq 2k$.
 There exist constants $c := c(q, d), k_0 := k_0(q, d)$ such that every Boolean
 degree $d$ function $f$ on $J_q(n, k)$ with $k \geq k_0$ and $\Ef(f) \leq \frac12$ can be written as
 \[
	f = \sum_{\substack{A \leq B \\ 1 \leq \dim(A) + \codim(B) \leq d}} m_{AB} [A][B],
 \]
 where the $m_{AB}$ are integers with $|m_{AB}| \leq c$, and the number of proper, respectively, improper flags $(A, B)$
 with $m_{AB} \neq 0$ is bounded by $c n^{c}$, respectively, $c$.
\end{Theorem}

With $A$ and $B$ as in the theorem,
$\Ef([A]) \leq \Ef([P]) \leq 4q^{-n+k}$ with $P$ a point,
$\Ef([B]) \leq \Ef([H]) \leq 4q^{-k}$ with $H$ a hyperplane,
and $\Ef([A][B]) \leq \Ef([P][H]) \leq 4q^{-n+1}$, see Subsection \ref{subsec:counts}.
Thus, Theorem \ref{thm:main} implies (for $n \geq 2k$) that
\begin{align*}
  \Ef(f) \leq 4c(q^{-n+k}+q^{-k}+n^c q^{-n+1}) = O(q^{-k}).
\end{align*}
The Boolean degree $1$ function $[H]$ shows that this bound is tight.

The expression $c(q, d)$ will occur several times throughout the document.
Usually, it does not refer to the same constant. We are enlarging it whenever necessary.
We treat $k_0 = k_0(q, d)$ differently, as here it is reasonable to ask if $k_0 = 2d$ (and $n$ large) suffices. For $k$-uniform sets, $k \geq 2d$ is indeed enough, see \cite{Filmus2023,FV2023}. The same holds in $J_q(n, k)$ for $d=1$ by Theorem \ref{thm:degree1}.
Also note that our general structural result, Theorem \ref{thm:main},
easily recovers Theorem \ref{thm:degree1} for $n-k, k \geq k_0$.

There is a second reason for distinguishing $c(q, d)$ and $k_0(q, d)$:
The proof suggests that $c(q, d)$ can be taken small.
By that we mean that it is a polynomial over $q$ with a degree that is quadratic in $d$,
that is, $c(q, d) = O(q^{O(d^2)})$.
In contrast to that, the reader should think of $k_0(q, d)$ as very large.
The reason is that in our proof $k_0(q, d)$ relies on the density Hales-Jewett theorem.

In light of the fact that the list of examples for $d=1$
is rather short and pleasant looking,
one might wonder if a similar result is feasible for other degrees.
For $d=2$, we indeed can provide a characterization that is nicer than
our general structural theorem.
We call a function $\cJ$ a \textit{junta} of dimension $m$ if there exist subspaces $J, J^c$
with $\dim(J) + \codim(J^c) \leq m$,
such that $\cJ(X)$ is determined by $X \cap J$ and $X+J^c$.
In other words, $\cJ(X) = \cJ(Y)$ if $X \cap J = Y \cap J$
and $X + J^c = Y + J^c$.

\begin{Theorem}[Degree Two]\label{thm:maindeg2}
 Suppose that $n \geq 2k$.
 There exists a constant $k_0 := k_0(q)$ such that every Boolean
 degree $2$ function $f$ on $J_q(n, k)$ with $k \geq k_0$ and $\Ef(f) \leq \frac12$ can be written as
 \[
	f = \cJ + \sum_{(P,H) \in \cF} [P][H],
 \]
 where $\cJ$ is a junta of dimension $20q$ and $\cF$ is a family
 of point-hyperplane flags.
\end{Theorem}

\begin{figure}[t]
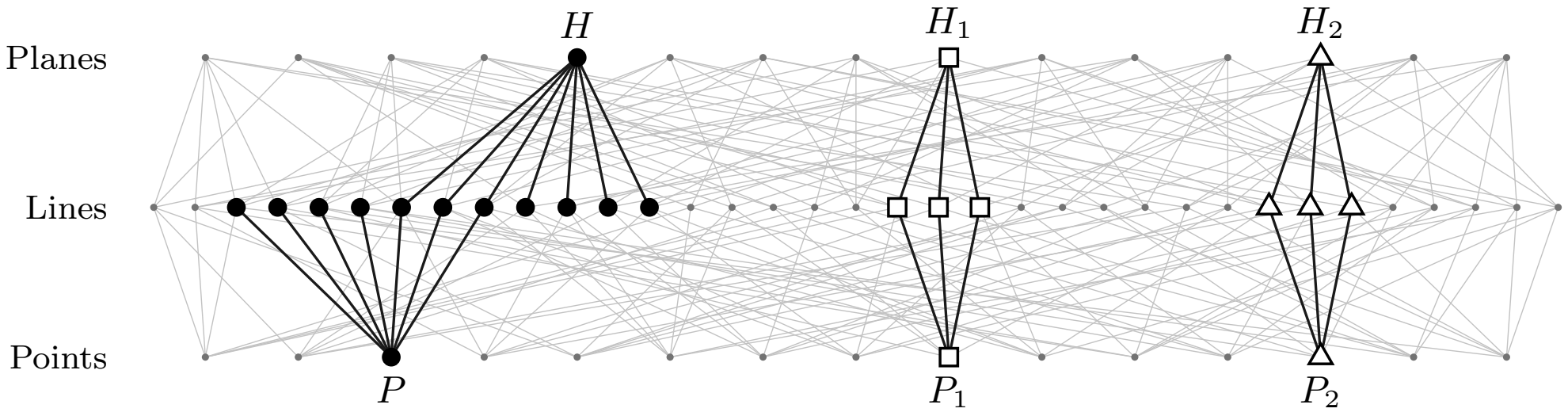

  \centering
  \CLdegreetwo
  \caption{An illustration of Theorem \ref{thm:maindeg2}
  in $J_2(4, 2)$ with $f = \cJ + [P_1][H_1] + [P_2][H_2]$, where the junta is $\cJ = [P]+[H]-[P][H]$.}\label{fig:degree2}
\end{figure}

A standard $p$-rank argument bounds the number of summands in Theorem \ref{thm:maindeg2} by
$( 1 + \binom{n+q-2}{q-1} )^2$, see \cite{Smith69}.
The bound of $20q$ is, up to a constant factor, tight, see Section \ref{sec:degreetwo}.

We can also use our methods to generalize the results in the spirit
of Theorem \ref{thm:metsch} that show that the smallest Boolean degree $d$
functions have a very constrained structure.

\begin{Theorem}[Small Families]\label{thm:smallfamilies}
  Fix an integer $d \geq 1$ and a real number $L > 0$.
  Suppose that $n \geq 2k$ and
  \[
   L < \frac{q^{n-k}-1}{q^{k-d+1}-1}.
  \]
  Then there exists a constant $k_0 := k_0(q, d, L)$ such that
  every Boolean degree $d$ function $f$ on $J_q(n, k)$  with $k \geq k_0$ and
  \[
    \Ef(f) \leq L \gauss{n-d}{k-d} \gauss{n}{k}^{-1}
  \]
  is one of
  \[
    0, \qquad [A], \qquad [B], \qquad [A] + [B],
  \]
  where $\dim(A) = \codim(B) = d$ and $A \nleq B$.
\end{Theorem}

\begin{Remark}
Some comments are in order.
 \begin{enumerate}[label=(\roman*)]
  \item Theorem \ref{thm:KMWdiv} can recover this result for $L=1$
if $k-i$ divides $n-i$ for all $i \in \{ 0, \ldots, d-1 \}$,
without any requirement on $k$ being large.
  \item For $n=2k$ and $d=1$, our result technically does not include $L=1$.
        This case can be also easily covered with our methods.
  \item Many variants of such a result are possible. For instance, if we require
  \[
   L < 0.99 q^{n-k},
  \]
  then $m_{AB} \in \{ 0, 1\}$ for all coefficients $m_{AB}$. Our
  techniques can be easily adjusted.
 \end{enumerate}
 \item We have $\frac{q^{n-k}-1}{q^{k-d+1}-1} \gauss{n-d}{k-d} = (1+o(1)) q^{n-2k+d-1} \gauss{n-d}{k-d}$. For $d=1$, better results are known.
 For instance, see Theorem \ref{thm:metsch} for $(n,k) = (4, 2)$, and \cite{Metsch2017} for $n=2k$.
\end{Remark}

\subsection{Applications}

%
Finally, let us discuss some easy applications of our structural results.
Proofs will be given in Section~\ref{sec:apps}.

\paragraph*{Intersecting Families}

The complete intersection theorem for sets due to Ahlswede and Khatchatrian \cite{AK1997}
is one of the fundamental results in extremal set theory.
The analog for vector spaces reads as follows.

\begin{Theorem}[Complete Intersection Theorem for Vector Spaces]
  Suppose that $n \geq 2k \geq 2$ and $k \geq t \geq 1$.
  Then a $t$-intersecting family $\cF$ of $k$-subspaces
  of $V(n, q)$ has size at most $\gauss{n-t}{k-t}$ with equality
  if and only if one of the following occurs:
  \begin{enumerate}[label=(\roman*)]
   \item The family $\cF$ consists of all $k$-subspaces that contain some fixed $t$-subspace.
   \item We have $n=2k$ and the family $\cF$ consists of all $k$-subspaces
   that are contained in a fixed $(2k-t)$-subspace.
  \end{enumerate}
\end{Theorem}

The first half of the theorem is due to Frankl and Wilson \cite{FW86},
while the second half is due to Tanaka \cite{Tanaka2006}.
For many parameters with $n > 2k$, Hsieh established this theorem \cite{Hsieh1975}.
The upper bound was shown by Frankl and Wilson in all generality \cite{FW86}.
A very elegant argument by Tanaka \cite{Tanaka2006} relying on
a deep result on distance-regular graphs by Brouwer, Godsil, Koolen, and Martin gives the characterization of equality \cite{BGKM2003}.
Theorem \ref{thm:smallfamilies}, when applicable, recovers it instantaneously.

\paragraph*{Designs \& Antidesigns}
Low degree Boolean functions on $J_q(n, k)$ occur naturally in many settings.
They have been studied as the natural complement of designs ({\it antidesigns})
in various contexts, for instance, see Delsarte \cite{Delsarte76a}, Roos \cite{Roos1982}, and Kiermaier et al.~\cite{KMW}.
De Winter and Metsch also studied degree $d$ functions that are $(d-1)$-designs, so-called equitable bipartitions or perfect colorings \cite{DWM2020}.
Here we obtain a nonexistence result.

\begin{Theorem}\label{thm:nodesigns}
 Fix $d \geq 1$.
 Then for $n-k, k$ sufficiently large,
 all nonconstant $1$-designs on $J_q(n, k)$
 have degree at least $d+1$.
\end{Theorem}

This is surprising as it is false in the hypercube.
For instance, $f(x) = 1-x_1-x_2+2x_1x_2$ is a counterexample for $d=2$ and any $n \geq 2$.
See also Construction 2 in \cite{Vorobev2020}.

If we take a subgroup $G$ of $P\Gamma{}L(n, q)$ that acts
transitively on points, then each orbit of $G$ on $\Omega^n_k$
is a $1$-design of $J_q(n, k)$. This brings us back to
permutation groups.

\paragraph*{Permutation Groups}

There is a natural generalization of Cameron and Liebler's
conjecture, Theorem \ref{thm:CL1}.

\begin{Theorem}\label{thm:irreducible}
  Fix $d \geq 1$.
  Suppose that $n \geq 2k$ and that $k$ is sufficiently large.
  Let $G$ be a subgroup of $P\Gamma{}L(n, q)$, acting naturally on $PG(n-1, q)$,
  with the same number of orbits on $d$-spaces as on $k$-spaces.
  Then one of the following cases occurs:
  \begin{enumerate}[label=(\roman*)]
   \item $G$ is irreducible and transitive on $k$-spaces;
   \item $G$ is reducible and
    \begin{enumerate}[label=(\arabic*)]
     \item every $G$-invariant subspace of $V$ has dimension at most $d$
          or codimension at most $d$;
     \item one (unique) orbit of $G$ on $k$-subspaces contains a proportion of $1 - O_{q,d}(q^{-k})$ of $\Omega^n_k$.
    \end{enumerate}
  \end{enumerate}
\end{Theorem}

\medskip

\noindent
Probably, as is the case for degree $1$,
group theoretic methods can easily strengthen this result.

\paragraph*{Complexity Measures}
One of the central areas for which the analysis of Boolean functions
is important is that of complexity theory. The degree of a function
is one complexity measure. Others include \textit{decision tree complexity},
\textit{block sensitivity}, \textit{sensitivity}, and \textit{certificate complexity}.
This has been extensively studied in various non-classical settings in \cite{DFLLV2026}.
For $J_q(n, k)$, the relationship between the various complexity measures
is completely open. While we leave this to future work,
we provide a small toy example for such an application in Subsection~\ref{subsec:acc}.

\subsection{Proof Overview}

In Section \ref{sec:prelim} we develop the needed theory for the proof of
our main theorem, Theorem \ref{thm:main}, which then proceeds in the following steps:
\begin{enumerate}
 \item In Section \ref{sec:sparsity}, Theorem \ref{thm:sparsity} shows that
      Boolean degree $d$ functions are sparse.
 \item In Section \ref{sec:coeff}, we define coefficients $\mu_{AB}$
      that will be later used to
      obtain the coefficients $m_{AB}$ in our structural result, Theorem \ref{thm:main}.
      In particular, Theorem \ref{thm:fewlargecoeffs} shows that we cannot have many coefficients $\mu_{AB}$ that are (in some sense) large.
  \item In Section \ref{sec:main}, we combine both observations.
    Step 1 implies that we can eventually ignore small coefficients $\mu_{AB}$,
    respectively, $m_{AB}$,
    while Step 2 controls the large coefficients.
    This already gives that our structural description is approximately correct.
    Then a standard hypercontractivity argument shows exactness.
\end{enumerate}

Subsection \ref{subsec:counts} recalls a variety of
counting tools in finite vector spaces that are used throughout the document.
The same goes for the general representation theory of the Grassmann graph $J_q(n, k)$
that is given in Subsection \ref{subsec:grassmann}.
We also recall some standard concepts from Boolean function analysis
in Subsection \ref{subsec:bfa}.

All other methods have a specific point of application.

\paragraph*{Methods in Step 1}
One fundamental problem of the Boolean function analysis in $J_q(n, k)$
is that the relevant eigenspaces have no nice orthonormal basis.
In contrast, the bilinear forms graph $H_q(n-k, k)$ embeds naturally
in $J_q(n, k)$ and there the restrictions of the relevant eigenspaces
suddenly have a convenient orthonormal basis (as it is a Cayley graph).
This is all well-known,
but due to our need to switch between the representation theory of both
graphs, in Subsection \ref{subsec:bilin}, we develop some notation that makes this
(we hope) easier for the reader to follow.
There we also show that the degree of a function in $J_q(n, k)$
and a randomly picked $H_q(n-k, k)$ is roughly the same.

It turns out that for $n=2k$, so $J_q(2k, k)$ and $H_q(k, k)$,
by duality, there exists a natural way of identifying certain vertices
of $J_q(2k, k)$ with the orthonormal basis of $H_q(k, k)$.
This is heavily utilized in Lemma \ref{lem:bil_mov_dim} which might be of independent interest.
It allows us (1) to bound the maximal weight of a vector in the basis,
and (2) to project the weights quite precisely onto a smaller dimensional space.
To our knowledge, this lemma and its applications are new
and it might have other applications.

The second ingredient is an application of the density Hales-Jewett theorem.
In Subsection \ref{subsec:DHJ} we develop its application to
certain subspaces in $J_q(n, k)$ that, for $n=2k$, relates naturally to $H_q(k, k)$.
Together with Lemma \ref{lem:bil_mov_dim}, this shows that a bounded degree $d$
function $f$ on $J_q(2k, k)$ (with $\Ef(f) \leq \frac12$) cannot be dense.
Then, by averaging, this is easily generalized to $J_q(n, k)$.
We are not aware of any similar prior application
of the density Hales-Jewett theorem.

Lastly, let us remark that the proof technique for this step is
very counterintuitive. It is a common theme to show a property $(P)$
for a big structure, here $J_q(2k, k)$, by first showing $(P)$ for a nice
substructure. A priori one might hope that $H_q(k, k)$ can play this role.
But for us $(P)$ is the statement \textit{Boolean degree $d$
functions are eventually sparse}. This is true for $J_q(2k, k)$,
but false for $H_q(k, k)$. The argument still works,
but only because we can look at all $H_q(k, k)$
naturally embedded in $J_q(2k, k)$ at once.

\paragraph*{Methods in Step 2}
We define the coefficients $\mu_{AB}$ using M\"obius inversion (twice) on
the subspace lattice. This is textbook technique that we recall in Subsection~\ref{subsec:counts}.
A second ingredient is that we investigate $f$ in the \textit{centralizer algebra}
of the Grassmann graph whose coordinatization
goes back to Dunkl \cite{Dunkl78}.
A third ingredient is that we can write a degree $d$ function
of $J_q(n, k)$ with respect to two bases of the eigenspaces,
a common argument in the theory of association schemes.
This allows us to control the coefficients in the centralizer algebra.
Then, in the actual application of the M\"obius inversion,
we utilize, as a fourth ingredient, the $q$-binomial identity,
see Lemma \ref{lem:polident} and Proposition \ref{prop:remainder}.
This allows us to avoid exact calculations.

We just described the methods used for Proposition \ref{prop:coeffbnd}
which bounds certain sums of the $\mu_{AB}$. To conclude the
proof of Theorem \ref{thm:fewlargecoeffs}, we use a
standard $p$-rank argument for the point-hyperplane incidence matrix
and then apply the classical Erd\H{o}s-Szekeres bound for Ramsey numbers.

\paragraph*{Methods in Step 3}
The methods in Step 3 are rather straightforward.
Unlike for the hypercube or $k$-subsets of $\{1, \ldots, n\}$,
the graph $J_q(n, k)$ has such good expansion properties
that different coefficients $\mu_{AB}$ and $\mu_{CD}$
usually do not interfere with each other.
(This is a common phenomenon in the extremal set theory over vector spaces.)
The proof concludes with a standard hypercontractivity
argument, see Theorem \ref{thm:bilinearHC1}.
Here we utilize hypercontractivity for the $H_q(n-k, k)$
which holds due to work by Evra, Kindler, and Lifshitz \cite{EKL24}.

\bigskip

\noindent
Sections \ref{sec:degreetwo} to \ref{sec:apps} apply our main structural theorem
(respectively, its more detailed version given in Theorem \ref{thm:NSdetailed}).
All these applications have relatively easy proofs.
One standard trick emerged, see Remark \ref{rem:method}.

\subsection{AI Declaration}

Most results were obtained in interaction between the authors and ChatGPT Astra 6.
The authors decided what might be the right
theorem to prove -- hopefully, the reader agrees with our choices --
while the LLM told us which of our suggested theorems are true.
Of course we completely rewrote and restructured the proofs suggested
by the LLM, so that we ourselves understand them.
We also used AI for generating the images within the article.
The authors subsequently developed, refined, and independently verified
all arguments and take full responsibility for the contents of the paper.

\section{Preliminaries \& Notation} \label{sec:prelim}

Let us recall some standard results which will be used
in the classification result.

\subsection{Counting in Vector Spaces}\label{subsec:counts}

Here we give some standard counts in $V = V(n, q)$.

Put $[n] := [n]_q := \frac{q^n-1}{q-1}$.\footnote{%
At first sight there is some risk of ambiguity
due to the notation $[A]$ used
for Boolean functions earlier.
This is no problem throughout the document.
In the one case, the argument is an integer,
always denoted by a lower case letter. In the other case,
the argument is a subspace, always denoted by an upper case letter.}
We define the Gaussian coefficient by
\[
 \gauss{n}{k} := \gauss{n}{k}_q := \begin{cases}
                                    \prod_{i=1}^{k} \frac{[n-i+1]_q}{[i]_q} & \text{ if } 0 \leq k \leq n, \\
                                    0 & \text{ otherwise.}
                                   \end{cases}
\]
There is no ambiguity as $q$ is always fixed.
In particular, we always assume that $q \geq 2$.
It is easily verified that $|\Omega_k^n| = \gauss{n}{k}$.
By duality, $\gauss{n}{k} = \gauss{n}{n-k}$.
The following crude estimate on $\gauss{n}{k}$ often suffices.

\begin{Lemma}\label{lem:gaussbnd}
	For $n \geq k \geq 0$,
	\[
	 q^{k(n-k)} \leq \gauss{n}{k} \leq 4 q^{k(n-k)}.
	\]
\end{Lemma}
\begin{proof}
 By definition,
 \begin{align*}
  \gauss{n}{k} = q^{k(n-k)} \prod_{i=1}^{k} \frac{1-q^{-n+i-1}}{1-q^{-i}}.
 \end{align*}
 Standard calculus shows that the product is between $1$ and $q^2/(q^2-q-1) \leq 4$ for all $q \geq 2$, see Lemma~3.5 in \cite{NP1995}.
\end{proof}

We will also repeatedly count subspaces with a prescribed intersection.

\begin{Lemma}\label{lem:subcnts}
	Suppose $n \geq a, b \geq d, e \geq 0$. Fix $A \in \Omega_a^n$
	and $D \in \Omega_d^n$ with $D \subseteq A$.
	\begin{enumerate}[label=(\roman*)]
	 \item Then the number of $B \in \Omega_b^n$ with $A \cap B = D$ equals
	\[
	 q^{(a-d)(b-d)} \gauss{n-a}{b-d}.
	\]
	\item Now fix a complement $C$ of $A$ and, additionally, some $E \leq C$ with $E \in \Omega^n_e$.
	Then the number of $B \in \Omega_b^n$ with $A \cap B = D$
	and $B \cap C = E$ equals
	\[
	 \gauss{a-d}{b-d-e} \gauss{n-a-e}{b-d-e} \prod_{h=0}^{b-d-e-1} (q^{b-d-e} - q^h).
	\]
	\end{enumerate}
\end{Lemma}
\begin{proof}
 For the first assertion, count ordered bases $(b_1, \ldots, b_n)$ of $V(n, q)$
 with
 \[
  D = \< b_1, \ldots, b_d \>, A = D + \< b_{d+1}, \ldots, b_a \>, B = D+\< b_{a+1}, \ldots, b_{a+b-d} \>
 \]
 in two ways.
 For the second assertion, count ordered bases with the same conditions on $D$ and $A$ plus
 \begin{align*}
  & E = \< b_{a+1}, \ldots, b_{a+e} \>, \qquad C = E + \< b_{a+1}, \ldots, b_{a+(n-a)} \>, \\
  & B = D+E + \<b_{d+1}+b_{a+e+1}, \ldots, b_{d+(b-d-e)}+b_{a+e+(b-d-e)}\>.\qedhere
 \end{align*}
\end{proof}

For us, the most common case will be that $d=0$, respectively, $d=0$ and $n=a+b$.
Then we obtain the easy to read expressions $q^{ab} \gauss{n-a}{b}$, respectively, $q^{ab}$.
Finally, the following $q$-Vandermonde identity is useful.

\begin{Lemma}\label{lem:pascal}
	Let $m, n, k \geq 0$. Then
	\[
	 \gauss{m+n}{k} = \sum_{h=0}^m q^{(m-h)(k-h)} \gauss{n}{k-h} \gauss{m}{h}.
	\]
\end{Lemma}
\begin{proof}
 The left-hand side counts the $k$-subspaces in $V(m+n, q)$.
 Now fix an $m$-subspace $M$ in $V(m+n, q)$ and count the number of $k$-subspaces
 by their intersection with $M$ using Lemma \ref{lem:subcnts}(i).
\end{proof}

In particular, we obtain the \textit{$q$-analog of Pascal's identity} as
\begin{align}
 \gauss{n}{k} = \gauss{n-1}{k-1} + q^k \gauss{n-1}{k} = q^{n-k} \gauss{n-1}{k-1} + \gauss{n-1}{k}. \label{eq:pascal}
\end{align}

\begin{Lemma}\label{lem:polident}
 For every integer $n \geq 0$ and every complex number $z$,
 \[
  \sum_{a=0}^n (-1)^{n-a} q^{\binom{n-a}{2}} \gauss{n}{a} z^a = \prod_{h=0}^{n-1} (z - q^{h}).
 \]
\end{Lemma}
\begin{proof}
 The claim is clear for $n=0$. The general assertion follows from Equation \eqref{eq:pascal}
 and induction on $n$.
\end{proof}

We need the following consequence of the lemma.

\begin{Proposition}\label{prop:remainder}
 Let $H(x, y)$ be a rational function with nonzero denominator at $(0, 0)$.
 For any nonnegative integers $m, n$, we can write
 \[
  \sum_{a=0}^m \sum_{b=0}^n (-1)^{(m-a)+(n-b)} q^{\binom{m-a}{2}+\binom{n-b}{2}} \gauss{m}{a} \gauss{n}{b} H(q^a x, q^b y) = x^m y^n R(x, y),
 \]
 where $R(x, y)$ is a rational function with nonzero denominator at $(0, 0)$.
\end{Proposition}
\begin{proof}
 Write $S(x, y)$ for the expression on the left-hand side.
 Expand $H(q^a x, q^b y)$ as a formal power series at $(0, 0)$, that is,
 \[
  H(q^a x, q^b y) = \sum_{i,j \geq 0} h_{ij} (q^a x)^i (q^b y)^j.
 \]
 By Lemma \ref{lem:polident},
 \begin{align*}
  & \sum_{a=0}^m (-1)^{m-a} q^{\binom{m-a}{2}} \gauss{m}{a} q^{a i} = \prod_{h=0}^{m-1} (q^{i}-q^h),\\
  & \sum_{b=0}^n (-1)^{n-b} q^{\binom{n-b}{2}} \gauss{n}{b} q^{b j} = \prod_{h=0}^{n-1} (q^{j}-q^h).
 \end{align*}
 Thus,
 \begin{align*}
  S(x, y) &= \sum_{a=0}^m \sum_{b=0}^n (-1)^{(m-a)+(n-b)} q^{\binom{m-a}{2}+\binom{n-b}{2}} \gauss{m}{a} \gauss{n}{b} \left( \sum_{i,j \geq 0} h_{ij} (q^a x)^i (q^b y)^j \right) \\
  &= \sum_{i,j \geq 0} h_{ij} x^i y^j \left( \sum_{a=0}^m (-1)^{m-a} q^{\binom{m-a}{2}} \gauss{m}{a} q^{ai} \right)
						\left( \sum_{b=0}^n (-1)^{n-b} q^{\binom{n-b}{2}} \gauss{n}{b} q^{bj} \right) \\
	&= \sum_{i,j \geq 0} h_{ij} x^i y^j \left( \prod_{h=0}^{m-1} (q^{i}-q^h) \right)
										\left( \prod_{h=0}^{n-1} (q^{j}-q^h) \right).
 \end{align*}
 Thus, every monomial $x^i y^j$ with $i < m$ or $j < n$ vanishes.
 Therefore, $x^m y^n$ divides the sum.
\end{proof}

\textit{M\"obius inversion} for the subspace lattice of $V(n, q)$, see \cite{vLW}, Chapter 25, says that
if $F, G$ are functions from a set of all subspaces into an additive group satisfying
\[
 G(X) = \sum_{A \leq X} F(A), 
\]
for all $X$, then
\[
 F(X) = \sum_{A \leq X} (-1)^{x-a} q^{\binom{x-a}{2}} G(A),
\]
where $x=\dim(X)$ and $a = \dim(A)$.

\begin{Lemma}\label{lem:doubleM}
	For any function $G$ on flags $(A, B)$, consider the function $F$ defined by
	\[
	 F(A, B) = \sum_{\substack{C \leq A\\ B \leq D}} (-1)^{(a-c)+(b-e)} q^{\binom{a-c}{2}+\binom{b-e}{2}} G(C, D),
	\]
	where $a = \dim(A)$, $b= \codim(B)$, $c = \dim(C)$, $e = \codim(D)$.
	Then
	\[
	 G(A, B) = \sum_{\substack{C \leq A\\ B \leq D}} F(C, D).
	\]
\end{Lemma}
\begin{proof}
 Apply the M\"obius inversion for subspaces twice: once for $F(A, B)$ with $B$ fixed,
 once for $F(A, B)$ with $A$ fixed.
\end{proof}

\subsection{The Grassmann Scheme} \label{subsec:grassmann}

We will give a brief introduction to the Grassmann scheme.
Our notation is based on Vanhove's PhD thesis \cite{Vanhove}, Chapter 3.
See \cite{BCN}
for the general theory of distance-regular graphs, and, more specifically,
Delsarte's Example I for association schemes on lattices \cite{Delsarte76a}.
The field size $q$ is always fixed.

Define the relation $R^{ni}_{ab}$ with $0 \leq i \leq \min(a, b, n-a, n-b)$ by
\[
 R^{ni}_{ab} = \{ (A, B) \in \Omega_a^n \times \Omega_b^n: \dim(A \cap B) = \min(a, b)-i\}.
\]
For $n \geq 2k$, $(\Omega_k, \{ R^{n0}_{kk}, \ldots, R^{nk}_{kk} \})$ is the
\textit{Grassmann scheme}. The graph with adjacency relation $R^{n1}_{kk}$ is
the \textit{Grassmann graph}, denoted by $J_q(n, k)$.
More generally, write $C^{ni}_{ab}$ for the matrix corresponding to $R^{ni}_{ab} \subseteq \Omega_a^n \times \Omega_b^n$, where
\[
 (C^{ni}_{ab})_{A,B} = \begin{cases}
                     1 & \text{ if } \dim(A \cap B) = \min(a,b)-i,\\
                     0 & \text{ otherwise.}
                    \end{cases}
\]
Let $A_{nai} := C^{ni}_{aa}$ be the adjacency matrix of the graph
with adjacency relation $R^{ni}_{aa}$. Then, for fixed $n$ and $a$,
the $A_{nai}$ can be diagonalized
simultaneously and, therefore, have $\min(n-a,a)+1$ common eigenspaces $V_i = V_{i}^{na}$.
As the $A_{nai}$ are symmetric and real, the eigenspaces are pairwise orthogonal.
Thus, we find an orthogonal decomposition
\[
 \Rf^{\Omega_a^n} = \bigoplus_{i=0}^{\min(n-a,a)} V_i^{na}.
\]
Write $C^n_{ab}$ for $C^{n0}_{ab}$ as we will mostly work with these.
It is well-known, e.g. \cite{Vanhove}, Corollary 3.2.3, that
there exists an ordering of the common eigenspaces such that
\[
 \Im(C_{ab}^n) = \bigoplus_{i=0}^{\min(a,b,n-a,n-b)} V_i^{na}.
\]
Note that $V_0^{na}$ is spanned by the all-ones vector.
By the definition of $C_{ab}^n$, \[\dim(V_i^{na}) = \gauss{n}{i} - \gauss{n}{i-1}.\]

\paragraph*{Boolean Degree $\mathbf d$ Functions}
It is well-known that, if $\min(a, n-a) \leq \min(b, n-b)$, then
$C^n_{ba}$ is injective, see \cite{Kantor1972}.
For $n \geq 2k$ and $k \geq d$, call $f$ a {\it degree $d$ function} on $J_q(n, k)$
if it lies in $\Im(C_{kd}^n)$.
In other words, $f$ is
a vector in $V_0^{nk} \oplus V_1^{nk} \oplus \cdots \oplus V_d^{nk}$.
If $f$ is a degree $d$ function, then there exist unique representations
\begin{align}
 f = \sum_{\dim(A) = d} m_A [A] \qquad \text{ and, by duality, } \qquad f = \sum_{\dim(B) = n-d} m_B [B]. \label{eq:chard}
\end{align}
Let $E_i = E_i^{nk}$ denote the projection matrix onto $V_i = V_i^{nk}$.
As the $E_i^{nk}$ are idempotent, we find
\begin{align}
  \gauss{n}{i} - \gauss{n}{i-1} = \dim(V_i^{nk}) = \rk(E_i^{nk}) = \tr(E_i^{nk}).\label{eq:diagE}
\end{align}
Let $P_{ij} = P^{nk}_{ij}$ denote the eigenvalue of $A_j = A_{nkj}$ with eigenspace $V_i = V_i^{nk}$.
We have
\begin{align*}
P_{ij} &= \sum_{h=0}^j (-1)^{j-h} \, q^{hi + \binom{j-h}{2}} \,
\gauss{k-i}{h} \gauss{k-h}{j-h} \gauss{n-k-i+h}{h} \\
&= \sum_{h=0}^i (-1)^{i-h} \, q^{j(j-i+h) + \binom{i-h}{2}} \,
\gauss{i}{h} \gauss{k-h}{j} \gauss{n-k-i+h}{n-k-j},
\end{align*}
see Delsarte \cite{Delsarte76a}, Theorem 10,
and Eisfeld \cite{JE}, Theorem 2.7.
In particular, the degree $v_i$ of the distance-$i$ graph of $J_q(n, k)$
is given by
\[
 v_i = P_{0i} = q^{i^2} \gauss{k}{i} \gauss{n-k}{i},
\]
(see Lemma \ref{lem:subcnts}(i)) and the eigenvalues of the Grassmann graph $J_q(n, k)$ are
\begin{align}
 \theta_j := P_{j1} = q^{j+1} [k-j][n-k-j] - [j]. \label{eq:evgrassmann}
\end{align}
Define
\[
 E_j' = \prod_{\substack{0 \leq i \leq d\\ i \neq j}} \frac{A_1-\theta_i I}{\theta_j - \theta_i}.
\]
The matrix $E_j'$ can substitute $E_j$ for us due to the following lemma.

\begin{Lemma}\label{lem:Eprime}
 Suppose $j \leq d$.
 Let $f$ be a degree $d$ function on $J_q(n, k)$ ($n \geq 2k$). Then $E_j f = E_j' f$.
\end{Lemma}
\begin{proof}
  Note that $A_1 = \sum \theta_i E_i$. Hence, $A_1 E_i = \theta_i E_i$ and $f = \sum_{i=0}^d E_i f$.
  For a degree $d$ function $f$ on $J_q(n, k)$,
  \[
   (A_1 - \theta_i I) f = \sum_{\ell=0}^k (\theta_\ell-\theta_i) E_\ell f = \sum_{\substack{0 \leq \ell \leq d\\ \ell \neq i}} (\theta_\ell-\theta_i) E_\ell f.
  \]
  Applying this identity to all factors in the definition of $E_j'$ yields the assertion.
\end{proof}

\begin{Corollary}\label{cor:Ejbounded}
 Suppose $j \leq d$.
 Let $f$ be a $1$-bounded degree $d$ function on $J_q(n, k)$ ($n \geq 2k$). Then $E_j f$ is bounded by a constant $K(q, d)$.
\end{Corollary}
\begin{proof}
  By Lemma \ref{lem:Eprime}, $E_j f = E_j' f$. Hence,
  \begin{align*}
   |(E_j f)(X)|
  & \leq \prod_{\substack{0 \leq i \leq d\\ i \neq j}} \frac{\theta_0 + |\theta_i|}{|\theta_j - \theta_i|} \cdot \max |f(Y)| \leq \prod_{\substack{0 \leq i \leq d\\ i \neq j}} \frac{2\theta_0}{|\theta_j - \theta_i|}\\
  & \leq \prod_{\substack{0 \leq i \leq d\\ i \neq j}} \frac{8 q^{n-1}}{ \frac14 q^{n-d-1} }
  \leq 32^d \cdot q^{d^2}.
  \end{align*}
  Here we used that $f$ is $1$-bounded, $|\theta_i| \leq \theta_0 \leq 4 q^{n-1}$,
  and $|\theta_j-\theta_i| \geq \frac14 q^{n-\max(i,j)-1} \geq \frac14 q^{n-d-1}$.
  The inequalities are easily verified using Equation \eqref{eq:evgrassmann}.
\end{proof}

\paragraph*{Distance-regular graphs}
A graph is a \textit{distance-regular graph} if there exist constants $(b_i, c_i, a_i)$ such
that for fixed vertices $x, y$ at distance $i$,
the number of neighbors
of $y$ at distance $i+1$ from $x$ is $b_i$, at distance $i-1$ from $x$ is $c_i$,
and at distance $i$ from $x$ is $a_i$, respectively.
In particular, $v_1 = b_i+c_i+a_i$. In other words,
\begin{align}
 A_1 A_i = b_{i-1} A_{i-1} + a_i A_i + c_{i+1} A_{i+1}. \label{eq:grassmannrec}
\end{align}
The graph $J_q(n, k)$ is distance-regular with
\[
 b_i = q^{2i+1} [k-i] [n-k-i] \qquad \text{ and } \qquad c_i = [i]^2.
\]

\paragraph*{Extensions}
We will repeatedly need to extend functions from smaller to bigger subspaces.
Let $w$ be a function on $J_q(n,b)$ with $w\in V_b^b$.
Then we can extend $w$ to all subspaces of $V(n,q)$ by putting
\[
 w(C)=\sum_{\substack{B\leq C\\\dim(B)=b}}w(B).
\]

\begin{Lemma}\label{lem:wt_identities}
  Suppose that $n-b\geq c\geq b$, and let $w\in V_b^b$.
  Consider the extension of $w$ to all subspaces.
  Then
  \begin{align}
   \sum_{\dim(C)=c}|w(C)|^2
   =q^{b(c-b)}\gauss{n-2b}{c-b}
      \sum_{\dim(B)=b}|w(B)|^2, \label{eq:XvsA}
  \end{align}
  and, for every $a$-subspace $A$ with $a\leq c$,
  \begin{align}
   &\Ef(w(C):A\leq C,\dim(C)=c) \label{eq:Xavg}\\ \notag
   &=q^{b(c-a)}\gauss{n-c}{b}\gauss{n-a}{b}^{-1}w(A)
   =\left(\prod_{m=0}^{b-1}
      \frac{1-q^{m+c-n}}{1-q^{m+a-n}}\right)w(A).
  \end{align}
\end{Lemma}
\begin{proof}
 Recall that $\Im(C_{bd})=V_0^b+\cdots + V_d^b$ for any $d<b$.
 Thus, the sum of $w(B)$ over all $b$-subspaces containing a
 fixed $d$-subspace is zero.
 For $d\leq b$, double count pairs $(B,D)\in\Omega_b\times\Omega_d$
 with $\dim(B)=b$, $\dim(D)=d$, and $D\leq B\cap A$.
 Then, writing $b'=\dim(B\cap A)$,
 \[
  \sum_B\gauss{b'}{d}w(B)
  =\sum_{D\leq A}\sum_{B\geq D}w(B)
  =\begin{cases}
     w(A) & \text{if }d=b,\\
     0 & \text{otherwise.}
    \end{cases}
 \]
 Now count pairs $(B,C)\in\Omega_b\times\Omega_c$
 with $B+A\leq C$. Then, by Lemma \ref{lem:pascal}
 and the double-count in the above,
 \begin{align*}
  \sum_{C\geq A}w(C)
  &=\sum_{C\geq A}\sum_{B\leq C}w(B)
    =\sum_B\sum_{C:B+A\leq C}w(B)\\
  &=\sum_B\gauss{n-\dim(B+A)}{c-\dim(B+A)}w(B)
    =\sum_B\gauss{n-b-a+b'}{n-c}w(B)\\
  &=\sum_{d=0}^{b}q^{d(c-b-a+d)}
      \gauss{n-b-a}{n-c-d}\sum_B\gauss{b'}{d}w(B)\\
  &=q^{b(c-a)}\gauss{n-b-a}{n-c-b}w(A)
    =q^{b(c-a)}\gauss{n-b-a}{c-a}w(A).
 \end{align*}
 To show Equation \eqref{eq:XvsA}, take $b=a$, multiply both sides by $w(A)$,
 and sum over all $b$-subspaces $A$.
 To show Equation \eqref{eq:Xavg}, divide by
 $\gauss{n-a}{c-a}$, the number of $C$ with $A\leq C$.
\end{proof}

\subsection{Boolean Function Analysis} \label{subsec:bfa}

We call a function $f$ on some domain $D$
\textit{bounded} if there exists a $c$
such that $|f(x)| \leq c$ for all $x \in D$.
We call a bounded function \textit{1-bounded}
if we can pick $c=1$.

Let $1 \leq p < \infty$.
For a function $f: D \rightarrow \Rf$, let $\| f \|_p$ denote
the $L^p$-norm of $f$, that is, for $D$ a finite set,
\[
 \| f \|_p^p = \Ef( |f(x)|^p: x \in D ) = \frac{1}{|D|} \sum_{x \in D} |f(x)|^p.
\]
Clearly,
\[
 \| f \|_2 \leq \| f \|_4.
\]
If for a function $f$ (under some assumption) and some universal constant $c$ also
\[
  \| f \|_4 \leq c \| f \|_2,
\]
then this is called \textit{hypercontractivity}.

\subsection{The Bilinear Forms Scheme} \label{subsec:bilin}

Let $n-k \geq k \geq 2$.
Consider the family $\cM_k^n$ of $(n-k) \times k$ matrices over
the field with $q$ elements.
Clearly, $|\cM^n_k| = q^{k(n-k)}$.
For $M, N \in \cM^n_k$, $d(M, N) = \rk(M-N)$
defines a metric. We denote the graph with $\cM^n_k$ as vertices,
two adjacent when $\rk(M-N) = 1$, by $H_q(n-k, k)$,
the \textit{bilinear forms graph}.
It was initially (for a special case) observed by Hua \cite{Hua49},
see Section 9.5 of \cite{BCN},
that such matrices can be identified with $k$-subspaces $A$
that are disjoint from a fixed $(n-k)$-subspace $W$ of $V = V(n, q)$:
Fix some $k$-subspace $A_0$ that is disjoint from $W$, that is,
\[
 V = A_0 \oplus W.
\]
Every $k$-subspace $A$ disjoint from $W$ can be (uniquely) written as
\[
 A = \{ x+M_A x: x \in A_0 \},
\]
where $M_A \in \cM^n_k$.\footnote{%
Lemma \ref{lem:subcnts}(i) has two standard proofs.
We used ordered bases.
The bijection described here gives the other proof.}
Clearly, $\dim(A \cap B) = k - \rk(M_A - M_B)$, so $H_q(n-k, k)$
is an induced subgraph of $J_q(n, k)$.
It is also well-known that $H_q(n-k, k)$ is a distance-regular
graph of diameter $k$ and, as for the Grassmann graph, we have $k+1$ eigenspaces
\[
 \tilde{V}_0^{nk} \oplus \tilde{V}_1^{nk} \oplus \cdots \oplus \tilde{V}_k^{nk}.
\]
See also Delsarte's Example II for association schemes on lattices \cite{Delsarte76a}.
We denote the orthogonal projection onto $\tilde{V}_i^{nk}$ by $\tilde{E}_i^{nk}$.
When we consider $H_q(n-k, k)$ embedded in $J_q(n, k)$, it is useful
to keep track of $W$. Let $\tilde{E}_{i,W}^{nk}$ denote the
$\left( \gauss{n}{k} \times \gauss{n}{k}\right)$-matrix indexed by $\Omega^n_k$ with
\[
 (\tilde{E}_{i,W}^{nk})_{XY} = \begin{cases}
                                (\tilde{E}_{i}^{nk})_{XY} & \text{ if } $X, Y$ \text{ disjoint from } W,\\
                                0 & \text{ otherwise.}
                               \end{cases}
\]

The utility of $H_q(n-k, k)$ for us is as follows:
\begin{enumerate}
 \item We can average over all embeddings of $H_q(n-k, k)$ in $J_q(n, k)$.
 \item The representation theory of $H_q(n-k, k)$ is much easier than that of $J_q(n, k)$ as $H_q(n-k, k)$ is a Cayley graph (with group $\mathrm{Hom}(A_0, W)$ and the rank $1$ matrices as the connection set).
 \item If $f$ is a degree $d$ function of $J_q(n, k)$, then its restriction $f_W$ to (any) $H_q(n-k, k)$ is a degree at most $d$ function too.
\end{enumerate}
We have already covered the first point.
Next let us discuss the second point.
Delsarte first described the eigenspaces of $H_q(n-k, k)$,
see Equation (3.1) in \cite{Delsarte78}.
Let $\Tr$ denote the absolute trace from the field with $q$ elements to the field
with $p$ elements, where $q=p^e$ and $p$ a prime, that is
\[
 \Tr(x) = x + x^p + \cdots + x^{p^{e-1}}.
\]
Put $\omega = \exp(2\pi i/p)$.
Let $\tr$ denote the matrix trace.
For each $(n-k) \times k$ matrix $N$, put
\[
 \chi_N(M) = \omega^{-\Tr(\tr(MN^T))}.
\]
As usual, for a function $g$ on $H_q(n-k, k)$, define
\[
 \tilde{g}(N) = \frac{1}{q^{k(n-k)}} \sum_M g(M) \overline{\chi}_N(M)
 = \Ef( g(M) \overline{\chi}_N(M): M).
\]
As the characters $\chi_N$ with $\rk(N) = i$ form an orthonormal basis of $\tilde{V}_i^{nk}$,
\[
 \tilde{E}_i^{nk} g = \sum_{\rk(N)=i} \tilde{g}(N) \chi_N.
\]

Lastly, we need to clarify the connection between
$V^{nk}_i$ and $\tilde{V}^{nk}_i$.
Recall that $W$ determines the embedding of $H_q(n-k, k)$.
For any such $W$, let $f_W$ denote the restriction to that $H_q(n-k, k)$.
For our fixed decomposition $V = A_0 \oplus W$,
put
\[
 \cY_i = \{ Y \in \Omega^n_{n-k}: V = A_0 \oplus Y, \dim(Y \cap W) = n-k-i \}.
\]
Then for $Y \in \cY_i$, let $M_Y^T \in \cM^n_k$ be the unique matrix with
\[
 Y = \{ w + M_Y w: w \in W \}.
\]
So the $Y \in \cY_i$ parameterize the rank $i$ characters.
In particular,
\begin{align}
 \tilde{E}_i^{nk} g = \sum_{Y \in \cY_i} \tilde{g}(M_Y^T) \chi_{M_Y^T}.\label{eq:rankd}
\end{align}
Now we can relate $V^{nk}_i$ and $\tilde{V}^{nk}_i$.

\begin{Lemma}\label{lem:degree_d_J_vs_H}
 Fix $d \geq 1$. Suppose that $n \geq 2k$. Then
 \[
  \left( \sum_{W \in \Omega^n_{n-k}} \tilde{E}^{nk}_{d,W} \right) (E^{nk}_0+\cdots+ E^{nk}_d)
    = q^{k(n-k)} \left( \prod_{h=0}^{d-1} (1-q^{d+h-n-1}) \right) E^{nk}_d.
 \]
 In particular, $f_W$, the restriction of a degree $d$ function
 $f$ on $J_q(n, k)$
 to the $k$-subspaces disjoint from $W$, has degree $d$ and satisfies
 \[
  \Ef( \| \tilde{E}^{nk}_d f_W\|_2^2: W )
  = \left( \prod_{h=d-1}^{2d-2} (1-q^{h-n}) \right) \| E_d^{nk} f \|_2^2.
 \]
\end{Lemma}
\begin{proof}
 After showing the first equation, the second equation is immediate
 as for $f$ a degree $d$ function, $(E^{nk}_0+\cdots+ E^{nk}_d)f = f$.
 Thus, in the remainder we will show the first equation.

 As $P\Gamma{}L(n, q)$ acts transitively on elements of $\Omega^n_{n-k}$
 and pairs $(X, X') \in \Omega^n_k \times \Omega^n_k$ with $\dim(X \cap X')$ fixed,
 the entry of $\sum_W \tilde{E}^{nk}_{d,W}$ at position $(X, X')$
 only depends on $\dim(X \cap X')$. Thus, the matrix $\sum_W \tilde{E}^{nk}_{d,W}$
 lives in the Bose-Mesner algebra and there exist scalars $\tau_i$ such that
 \[
  \sum_{W} \tilde{E}^{nk}_{d,W}
  = \sum_{i=0}^k \tau_{i} E^{nk}_i.
 \]
 It remains to show that $\tau_{i} = 0$ for $i < d$ and to determine $\tau_{d}$.
 For this, let $B \in \Omega^n_b$ and $b \leq d$.

 If $B$ meets $W$ nontrivially, then $[B]_W = 0$.
 Otherwise, let $B_0$ be the projection of $B$ onto a $k$-subspace
 $A_0$ from $W$, that is, $B_0 = (B+W) \cap A_0$. Then $B$ is contained in
 a $k$-subspace $A$ if and only if
 \[
  B = \{ x + M_A x: x \in B_0 \}.
 \]
 Fix a complement $A$ of $W$ that contains $B$.
 Then $B$ is contained in a $k$-subspace $C$
 precisely if $M_C = M_A + M_L$, where $L$ is a $k$-subspace that contains $B_0$
 and is disjoint from $W$.
 By Lemma \ref{lem:subcnts},
 there are $q^{(k-b)(n-k)}$ such $L$.
 For $Y \in \cY_i$, we get
 \begin{align}
   \widetilde{[B]}_W(M_Y^T) &= \frac{1}{q^{k(n-k)}} \sum_{M_C: C \geq B}  \omega^{\Tr(\tr(M_C M_Y))}
  = \frac{1}{q^{k(n-k)}} \sum_{L} \omega^{\Tr(\tr((M_A+M_L) M_Y))} \notag \\
  &= \frac{1}{q^{b(n-k)}} \omega^{\Tr(\tr(M_A M_Y))}
      \Ef( \omega^{\Tr(\tr(M_L M_Y))}: L ) \label{eq:formD}\\
  & = \begin{cases}
      \frac{1}{q^{b(n-k)}} \omega^{\Tr(\tr(M_A M_Y))} & \text{ if } \Im(M_Y) \leq B_0, \\
      0 & \text{ otherwise.}
     \end{cases}\notag
 \end{align}
 For the last step notice that if $\Im(M_Y) \leq B_0$,
 then $M_L M_Y = 0$ for all such $L$, so $\Ef( \omega^{\Tr(\tr(M_L M_Y))}: L ) = 1$.
 Furthermore, if $\Im(M_Y) \nleq B_0$, then the values of $\tr(M_LM_Y)$
 are uniformly distributed over $\Ff_q$.
 Thus, $\Ef(\omega^{\Tr(\tr(M_L M_Y))}: L) = 0$.
 In particular, $\widetilde{[B]}_W(M_Y^T) = 0$ for $i > d$.
 As the $B$ with $b=d$ span the functions of degree $d$,
 this shows that $f_W$ has degree $d$.
 For the remainder, we assume that $Y \in \cY_d$.

 If $b < d$, then the coefficients in Equation \eqref{eq:formD} are always zero.
 This immediately implies that $\tilde{E}^{nk}_{d,W}[B] = 0$.
 Thus, as $E^{nk}_b [B] \neq 0$,
 we obtain $\tau_{b} = 0$.

 If $b = d$, then the coefficients in Equation \eqref{eq:formD}
 are nonzero if and only if $\Im(M_Y) = B_0$.
 By Lemma \ref{lem:subcnts}(ii), there are
 $\prod_{h=0}^{d-1} (q^{n-k}-q^h)$ matrices $M_Y$ that correspond to
 a surjective map from $W$ onto $B_0$.
 Hence,
 \[
  \| \tilde{E}^{nk}_{d}[B]_W \|_2^2 = q^{-2d(n-k)} \prod_{h=0}^{d-1} (q^{n-k}-q^h)
   = q^{-d(n-k)} \prod_{h=0}^{d-1} (1 - q^{h-n+k}).
 \]
 By Lemma \ref{lem:subcnts}, of the $\gauss{n}{n-k}$ $(n-k)$-subspaces $W$
 of $V(n, q)$, precisely $q^{d(n-k)} \gauss{n-d}{k-d}$ are disjoint from a given $B$. Thus, averaging over all $W$, we obtain
 \[
  \Ef( \| \tilde{E}_{d}^{nk}([B]_W) \|_2^2: W) =
  \frac{\gauss{n-d}{k-d}}{\gauss{n}{k}}  \prod_{h=0}^{d-1} (1 - q^{h-n+k}).
 \]
 It remains to calculate $\| E_d^{nk}[B] \|_2^2$.
 By Equation \eqref{eq:diagE},
 \[
  \sum_{B'} | (E_d^{nd})_{B,B'} |^2 = ((E_d^{nd})^T E_d^{nd})_{B,B} = (E_d^{nd})_{B,B} = 1 - \gauss{n}{d-1} \gauss{n}{d}^{-1}.
 \]
 Thus,
 \[
  \| E_d^{nd}[B] \|_2^2 = \gauss{n}{d}^{-1} \left( 1 - \gauss{n}{d-1} \gauss{n}{d}^{-1} \right).
 \]
 For general $k$, by Lemma \ref{lem:wt_identities},
 \[
  \| E_d^{nk}[B] \|_2^2 = \frac{q^{d(k-d)} \gauss{n-2d}{k-d}}{\gauss{n}{k}} \cdot \left(1 - \gauss{n}{d-1} \gauss{n}{d}^{-1} \right).
 \]
  Comparing $\Ef( \| \tilde{E}_d^{nk}([B]_W) \|_2^2: W)$
  and $\| E_d^{nk}[B] \|_2^2$ gives $\tau_{d}$.
\end{proof}

More generally, one can show that $\sum_W \tilde{E}^{nk}_{d,W}$
lives in $\< E^{nk}_{d}, \ldots, E^{nk}_k \>$. Determining
the exact coefficients seems feasible.

\subsection{Hypercontractivity for the Grassmann Scheme}

For bilinear forms, Theorem 1.13 in \cite{EKL24} shows that hypercontractivity holds. In our notation, it reads as follows.

\begin{Theorem}[{Evra, Kindler, Lifshitz (2024)}] \label{thm:bilinearHC1}
  Fix $V = A_0 \oplus W$.
  There exists a constant $c = c(q, d)$ such that any
  degree $d$ function $g$ on $H_q(n-k, k)$ satisfies
  \[
   \|g\|_4^4 \leq c \|g\|_2^2 \cdot \max_{A \leq B} \Ef( | g(M_X) |^2: A \leq X \leq B ),
  \]
  where $X$ is a vertex of $H_q(n-k, k)$, and
  the maximum ranges over the flags $(A, B)$
  with $A \cap W = 0$, $B + W = V$, and $\dim(A) + \codim(B) \leq d$.
\end{Theorem}

This can be translated into a hypercontractivity statement for $J_q(n, k)$.

\begin{Proposition}\label{prop:globalHC}
 There exists a constant $c = c(q, d)$ such that any degree $d$ function $g$
 on $J_q(n, k)$ satisfies
 \[
  \| g \|_4^4 \leq c \| g \|_2^2 \cdot \max_{A \leq B} \Ef( |g(X)|^2: A \leq X \leq B ),
 \]
 where $\dim(A) + \codim(B) \leq d$.
\end{Proposition}
\begin{proof}
  Fix some $W \in \Omega^{n}_{n-k}$.
  By Lemma \ref{lem:degree_d_J_vs_H}, $g_W$ has degree (at most) $d$.
  Consider a flag $(A, B)$ as in Theorem \ref{thm:bilinearHC1}.
  By Lemma \ref{lem:gaussbnd} and Lemma \ref{lem:subcnts}(i),
  the number of $X$ with $A \leq X \leq B$ in $H_q(n-k, k)$
  is at least $1/4$ of all $X$ with $A \leq X \leq B$.
  Thus, by Theorem \ref{thm:bilinearHC1},
  \[
   \| g_W \|_4^4 \leq 4 c \| g_W \|_2^2 \max_{A \leq B} \Ef( |g(X)|^2: A \leq X \leq B ).
  \]
  Averaging over all $W$ and replacing $c$ by $4c$ shows the assertion.
\end{proof}

\subsection{The Density Hales-Jewett Theorem} \label{subsec:DHJ}

The density Hales-Jewett theorem, see \cite{FK89,FK91,Polymath12}, is
a crucial ingredient for our argument.
We want to apply it in $H_q(n-k, k)$.
A \textit{combinatorial line} of $\{ 0, 1, \ldots, r\}^m$
is a word in
$\{0, 1, \ldots, r, \ast \}^m$ with at least one $\ast$.
We identify a combinatorial line with all elements
of $\{ 0, 1, \ldots, r \}^m$ that can be obtained by replacing all $\ast$ by the
same element of $\{0, 1, \ldots, r \}$.

\begin{Theorem}\label{thm:HJ}
  For all positive integers $r$ and all real $\delta > 0$
  there exists a positive integer $\mathrm{DHJ}(r+1, \delta)$
  such that if $m \geq \mathrm{DHJ}(r+1, \delta)$ and $A$ is
  any subset of $\{ 0, 1, \ldots, r \}^m$ of density at least $\delta$, then
  $A$ contains a combinatorial line.
\end{Theorem}

If $r=q-1$, for $q$ a prime power, and we identify the alphabet with $\Ff_{q}$,
then every combinatorial line is an affine line.
More generally, if $r = q^a-1$, then we can identify the alphabet with $\Ff_q^{a}$
and every combinatorial line is an affine $a$-space.
In the following, we apply a variant of this observation.

\begin{Corollary}\label{cor:VSdensity}
 Fix positive integers $a, b$, and $\delta \in (0, 1)$.
 Then there exists a constant $k_0 = k_0(q, a, b, \delta)$ such that
 for all $k \geq k_0$ the following holds in $V = V(k+b, q)$.
 Let $U \in \Omega_k^{k+b}$ and let $\cF$ be a family
 that contains at least a proportion of $\delta$ of the complements of $U$.
 Then there exists a $C \in \Omega_{a+b}^{k+b}$ with $U+C = V$
 such that every complement of $U$ contained in $C$ belongs to $\cF$.
\end{Corollary}
\begin{proof}
 Let $u_1, \ldots, u_k$ be a basis of $U$, and $w_1, \ldots, w_b$ be a basis
 of a complement $B_0$ of $U$. Then every complement $B$ of $U$ can be written as
 \[
  B = \< w_j + \sum_{i=1}^k x_{ij} u_i: 1 \leq j \leq b \>.
 \]
 Clearly, the $x_{ij}$ form a word of length $bk$ over $\Ff_q$,
 but we need a word over $\Ff_q^{ab}$.
 If $(x_{i1}, \ldots, x_{ib})$ is a letter,
 then the $x_{ij}$ form a word of length $k$ over $\Ff_q^b$.
 By grouping all but the last coordinates in tuples of length $a$,
 the $x_{ij}$ form a word of length $\lfloor k/a \rfloor$ over $\Ff_q^{ab}$.
 By averaging, we can fix the remaining $k - a \lfloor k/a \rfloor$ coordinates such that $\cF$ has at least density $\delta$ under this restriction.
 By Theorem \ref{thm:HJ}, for $k_0 = a \cdot \mathrm{DHJ}(q^{ab}, \delta)$, there exists a combinatorial line $L_C$ such that all $B$
 with coordinates in this line are in $\cF$.
 Now $C$ is the span of the complements represented by $L_C$.
\end{proof}

\section{Sparsity} \label{sec:sparsity}

The main result of this section is the following result which
shows that low degree Boolean functions on $J_q(n, k)$ are sparse.

\begin{Theorem}\label{thm:sparsity}
 Fix $q$ and $d$.
 For every $\eps > 0$, there exists a $k_0(q, d, \eps)$
 such that for any $n-k \geq k \geq k_0(q, d, \eps)$
 every $1$-bounded degree $d$ function $f$ on $J_q(n, k)$
 satisfies $\Var(f) < \eps$.
 In particular, if $f$ is Boolean and $\Ef(f) \leq \frac12$, then
 \[
  \Ef(f) < 2\eps.
 \]
\end{Theorem}

\begin{figure}[t]
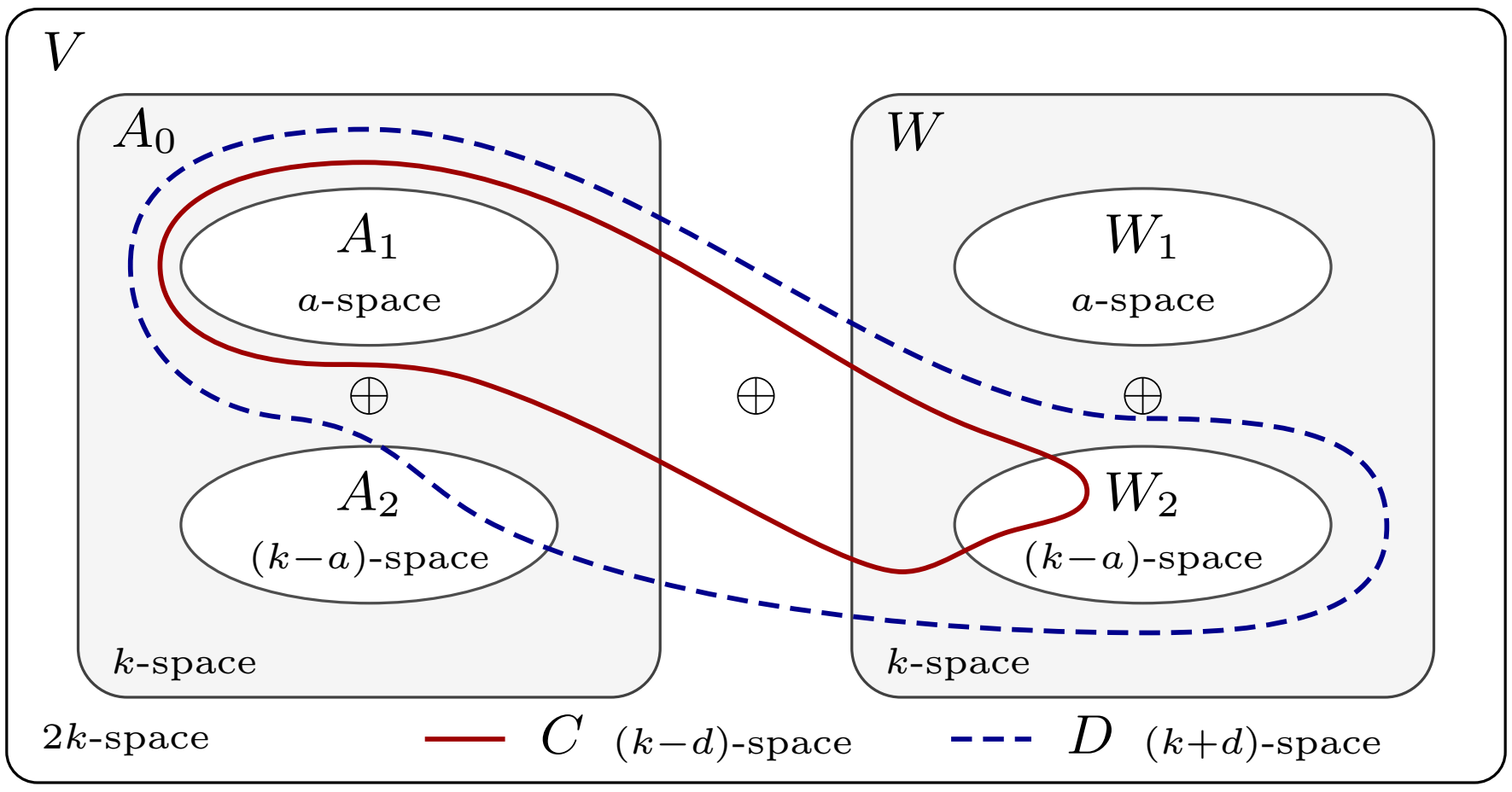

  \centering
  \scalebox{1.35}{\GrassmannDecomposition[\GrassmannCD]}
  \caption{The decomposition $V = A_0 \oplus W = (A_1 \oplus A_2) \oplus (W_1 \oplus W_2)$.}\label{fig:CD}
\end{figure}

By averaging, it suffices to show Theorem \ref{thm:sparsity}
for $J_q(2k, k)$.
For this, we decompose $V = V(2k, q)$ in the following way.
Let $k \geq a+d \geq 0$.
Fix a $(k-d)$-subspace $C$ and a $(k+d)$-subspace $D$ with $C \leq D$.
Choose a decomposition of $V = V(2k, q)$ such that
\begin{align}
 & V = A_0 \oplus W, && A_0 = A_1 \oplus A_2, && W = W_1 \oplus W_2, \label{fancydecomp} \\
 \intertext{and}
 & C = A_1 \oplus (C \cap W_2), && D = A_1 \oplus (D \cap A_2) \oplus W_2, \notag
\end{align}
where $\dim(A_0) = \dim(W) = k$, and $\dim(A_1) = \dim(W_1) = a$.
Here $\dim(W_2) = k-a$ and $\dim(C \cap W_2) = k-d-a$,
so $\dim(W_2/(C \cap W_2)) = d = \dim(D \cap A_2)$.
See Figure \ref{fig:CD}.
Thus,
\begin{align}
 D/C \cong (D \cap A_2) \oplus W_2/(C \cap W_2). \label{eq:idCD}
\end{align}
Fix a $(k-a)$-subspace $Y_0 \leq (D \cap A_2) \oplus W_2$ satisfying
\begin{align*}
 & Y_0 \cap A_2 = 0, && Y_0 \cap W_2 = C \cap W_2.
\end{align*}
Then, similar to our discussion on bilinear forms in Subsection \ref{subsec:bilin},
\[
 Y_0 = \{ w + M_{Y_0} w: w \in W_2 \},
\]
where $\Ker(M_{Y_0}) = C \cap W_2$ and $\Im(M_{Y_0}) = D \cap A_2$.
Let
\[
 Y_0' = (A_1+Y_0)/C.
\]

As before, let $f_W$ denote
the restriction of a function $f$ on $J_q(n, k)$ to $H_q(k, k)$ with $W$ as above.
Furthermore, let $f_{CD}$ denote its restriction to  all subspaces $X$ with $C \leq X \leq D$ and $X \cap (C + W_2) = C$.
These $X$ correspond to complements of $W_2/(C \cap W_2)$.
By \eqref{eq:idCD}, $f_{CD}$ is a function of $H_q(d, d)$.

\begin{Lemma}\label{lem:bil_mov_dim}
  Let $f$ be a degree $d$ function on $J_q(2k, k)$.
  Then, with the notation above,
  \[
   \tilde{f}_{CD}(M_{Y_0'}^T) = q^{d(k-a-d)} \sum_{Y} \tilde{f}_W(M_Y^T),
  \]
  where the sum ranges over the $q^{2ad}$ subspaces $Y \in \cY_d$ with $Y_0 = (A_1+Y) \cap (A_2 \oplus W_2)$.
\end{Lemma}

\begin{proof}
By Lemma \ref{lem:subcnts}(ii), there are $q^{2ad}$ subspaces $Y$.
The rest of the proof is essentially a repetition
of the character evaluation in Lemma \ref{lem:degree_d_J_vs_H}.
As there, it suffices to take $f = [D']$ for some $d$-subspace $D'$.

If $D'\leq D$ and $D'\cap(C+W_2)=0$, let $M = M_{(D'+C)/C}$ be
the map corresponding to the complement $(D'+C)/C$ of $W_2/(C \cap W_2)$.
For the left-hand side, Equation \eqref{eq:formD} applied in $D/C$
to $[D']_{CD}$ gives
\[
 \widetilde{[D']}_{CD}(M_{Y_0'}^T) =
 \begin{cases}
    \frac{1}{q^{d^2}} \omega^{\Tr(\tr(M M_{Y_0'}))} &
    \text{ if } D' \leq D \text{ and } D' \cap (C+W_2) \text{ trivial},\\
    0 & \text{ otherwise.}
                               \end{cases}
\]
This covers the left-hand side of the equation in the assertion.

Now to the right-hand side.
As in the proof of Lemma \ref{lem:degree_d_J_vs_H}, define $D_0'$ to be the projection of $D'$ from $W$ onto $A_0$, that is,
$D_0' = (D'+W) \cap A_0$.
Then, as in the proof of Lemma \ref{lem:degree_d_J_vs_H},
$\tilde{[D']}_W(M_Y^T) = 0$ unless $\Im(M_Y) \leq D_0'$
and $D' \cap W$ is trivial.
By definition, $\dim(D \cap A_2) = d = \dim(D')$
and $D \cap A_2 = (M_Y(W_2) + A_1) \cap A_2 \leq (D_0'+A_1) \cap A_2$.
Thus, the projection of $D_0'$ from $A_1$ onto $D \cap A_2$ is an isomorphism.
Here $M_Y(W_2) = \{ M_Y w: w \in W_2 \}$ is the projection
of $Y \cap (A_0 \oplus W_2)$ onto $A_0$ from $W_2$, while $M_Y$
restricted to $W_1$ is an arbitrary linear map to $D_0'$.
Thus, there are $q^{ad}$ choices for $M_Y$.

Now, as in the proof of Lemma \ref{lem:degree_d_J_vs_H}, fix an $A \in \Omega^n_a$
in a complement of $W$ that contains $D'$.
Then, by Equation \eqref{eq:formD},
\begin{align*}
 \sum_Y \widetilde{[D']}_W (M_Y^T) &= \frac{1}{q^{kd}} \sum_{\substack{Y\\\Im(M_Y)=D_0'}} \omega^{\Tr(\tr(M_A M_Y))}
 = q^{ad-kd} \Ef( \omega^{\Tr(\tr(M_A M_Y))}: Y, \Im(M_Y) = D_0')\\
 &=
 \begin{cases}
  q^{d(a-k)} \omega^{\Tr(\tr(M_A M_{Y'}))} & \text{ if } D' \leq D,\\
  0 & \text{ otherwise.}
 \end{cases}
\end{align*}
Here $Y'$ is an arbitrary $Y$:
as in the proof of Lemma \ref{lem:degree_d_J_vs_H},
Equation \eqref{eq:formD} there,
$M_Y$ restricted to $W_2$ is constant
and $M_Y$ restricted to $W_1$ is free.
Thus, by the orthogonality of characters,
it is constant if $M_A(D_0') \leq W_2$ and $0$ otherwise.
As $D_0' \leq A_1 + (D \cap A_2)$, this is equivalent to $D' \leq D$.

Recall that $M_A M_{Y'}$ vanishes on $C \cap W_2$
and has its image in $W_2$,
so its induced map on $W_2/(C \cap W_2)$ is $M M_{Y_0'}$.
Thus,
\[
 \tr(M_A M_{Y'}) = \tr(M M_{Y_0'}).
\]
This concludes the proof.
\end{proof}

One useful application of Lemma \ref{lem:bil_mov_dim} is the following.

\begin{Corollary}\label{cor:charbound}
 For $Y \in \cY_d$
 and $f$ a $1$-bounded degree $d$ function on $J_q(2k, k)$, we have
 \[
  |\tilde{f}_W(M_Y^T)| \leq q^{d(d-k)}.
 \]
\end{Corollary}
\begin{proof}
 Apply Lemma \ref{lem:bil_mov_dim} with $a=0$, $C = Y \cap W$, $D = Y + W$, $Y_0 = Y$, and use $|\tilde{f}_{CD}(M_{Y/C}^T)| \leq 1$.
\end{proof}

We will also use some simple estimates on the size of $\cY_d$.

\begin{Lemma}\label{lem:sizeY}
 The following holds:
 \begin{enumerate}[label=(\roman*)]
  \item $\frac14 q^{d^2} \leq \prod_{h=0}^{d-1} (q^d-q^h) \leq q^{d^2}$;
  \item $\frac{1}{4} q^{2kd-d^2} \leq |\cY_d| \leq q^{2kd}$;
 \end{enumerate}
\end{Lemma}
\begin{proof}
  For both assertions, the upper bounds are trivial.

  For the lower bound in (i), note that the product is smallest for $q=2$ and
  recall $\prod (1-x_i) \geq 1- \sum x_i$ for $0 \leq x_i \leq 1$. Then
  \[
   \prod_{i=1}^\infty (1-2^{-i}) \geq \frac12 \cdot \frac34 \cdot \left( 1-\sum_{i=3}^\infty 2^{-i} \right) > \frac14.
  \]
  For the lower bound in (ii), note that
  there are $\gauss{k}{k-d} = \gauss{k}{d}$ choices for $Y \cap W$.
 By Lemma \ref{lem:subcnts}(ii) and Lemma \ref{lem:gaussbnd}, we have
 \[
  |\cY_d| = \gauss{k}{d}^2 \prod_{h=0}^{d-1} (q^d-q^h) \geq \left( q^{d(k-d)} \right)^2 \cdot  \frac14 q^{d^2} \geq \frac{1}{4} q^{2kd-d^2}. \qedhere
 \]
\end{proof}

Now we want to apply the density Hales-Jewett theorem in
our particular setting, using dense families in $\cY_d$.
This is the one part in this paper where we need $n=2k$.

\begin{Lemma}\label{lem:bilinearHJapp}
 There exists a constant $k_0 = k_0(q, a, d, \delta)$
 such that for all $k \geq k_0$ the following holds.
 If $\cF \subseteq \cY_d$ has density at least $\delta$,
 then there exists a decomposition as in Equation \eqref{fancydecomp}
 and a $Y_0 \in \Omega_{k-a}^{2k}$
 such that all the $q^{2ad}$ subspaces $Y \in \Omega_k^{2k}$ as in Lemma \ref{lem:bil_mov_dim} are in $\cF$.
\end{Lemma}
\begin{proof}
 Fix a basis $a_1, \ldots, a_k$ of $A_0$ and a basis $w_1, \ldots, w_k$ of $W$.
 For each $Y$, pick an ordered basis $y_1, \ldots, y_d$ of $\Im(M_Y)$.
 Then we can write
 \[
  M_Y(w_i) = \sum_{j=1}^d z_{ij} y_j.
 \]
 Put $z_j = \sum_{i=1}^k z_{ij} a_i$. As $M_Y$ has rank $d$,
 the vectors $z_1, \ldots, z_d$ are linearly independent.
 Thus, each choice of $y_1, \ldots, y_d$ determines a tuple $(y_1, \ldots, y_d, z_1, \ldots, z_d)$, where $y_1, \ldots, y_d$ and $z_1, \ldots, z_d$ are each independent and in $A_0$.
 Conversely, every such tuple determines $Y$.
 For each $Y$ we have $\prod_{h=0}^{d-1} (q^d-q^h)$ choices for $y_1, \ldots, y_d$.
 Clearly, there are $q^{2kd}$ ordered tuples in $A_0$.
 Thus, by Lemma \ref{lem:sizeY}, the proportion of $2d$-tuples representing members of $\cF$ is at least
 \[
  \frac{\delta |\cY_d| \cdot \prod_{h=0}^{d-1}(q^d-q^h)}{q^{2kd}} \geq \frac{\delta}{16}.
 \]
 For $e_i$ denoting the standard basis, identify each tuple with the $2d$-subspace
 \[
  Z = \< e_j + y_j: 1 \leq j \leq d \> + \< e_{d+j} + z_j: 1 \leq j \leq d \>
 \]
 in $A_0 \oplus \Ff_q^{2d}$.
 Note that $Z$ is a complement of $A_0$ in $A_0 \oplus \Ff_q^{2d}$.
 By applying Corollary \ref{cor:VSdensity} with $b=2d$ and $\frac{\delta}{16}$ for
 the density, we find a subspace $C \in \Omega^{k+2d}_{a+2d}$ with
 $\dim(C \cap A_0) = a$. Pick $A_1 = C \cap A_0$.
 Without loss of generality, $a_1, \ldots, a_a$ is a basis of $A_1$.
 Put
 \[
  A_2 = \< a_{a+1}, \ldots, a_k\>,\qquad
  W_1 = \< w_1, \ldots, w_a\>,\qquad
  W_2 = \< w_{a+1}, \ldots, w_k\>.
 \]
 The complements of $A_0$ contained in $C$ correspond
 precisely to the tuples obtained from taking a fixed tuple
 $(y_1, \ldots, y_d, z_1, \ldots, z_d)$ and adding (arbitrary)
 vectors of $A_1$ to each $y_j$ and $z_j$.
 In particular, we can assume $y_j, z_j \in A_2$, so we are looking at tuples
 \[
  (y_1, \ldots, y_d, z_1, \ldots, z_d) + (y_1', \ldots, y_d', z_1', \ldots, z_d')
 \]
 with $y_j, z_j \in A_2$ fixed and $y_j', z_j' \in A_1$.
 As $\dim(A_1)=a$, this gives $q^{2ad}$ members of $\cF$.

 Let $Y'$ be the member of $\cF$ corresponding to
 $(y_1, \ldots, y_d, z_1, \ldots, z_d)$.
 Then $\Im(M_{Y'}) \leq A_2$ and $M_{Y'}(W_1) = 0$.
 Put
 \[
  Y_0 = \{ w + M_{Y'} w: w \in W_2 \}.
 \]
 Here $M_{Y'}$ restricted to $W_2$ is $M_{Y_0}$ and has rank $d$.
 Thus, $Y_0$ satisfies the conditions of Lemma \ref{lem:bil_mov_dim}.
 In particular, all $q^{2ad}$ members of $\cF$ satisfy
 $Y_0 = (A_1+Y) \cap (A_2 \oplus W_2)$.
\end{proof}

Now we can prove the key observation:
a Boolean degree $d$ function $f$ has vanishing rank-$d$ weight
on each $H_q(n-k, k)$ (independent of $W$).

\begin{Proposition}\label{prop:smallonbilinear}
 Fix $d \geq 1$ and $\eps > 0$.
 Then there exists a $k_0 = k_0(q, d, \eps)$ such that,
 for all $k \geq k_0$ and all $W \in \Omega^{2k}_k$,
 every $1$-bounded degree $d$ function $f$
 on $J_q(2k, k)$ satisfies
 \[
  \| \tilde{E}_d^{2k,k} f_W \|_2^2 < \eps.
 \]
\end{Proposition}
\begin{proof}
 Suppose for a contradiction that $\| \tilde{E}_d^{2k,k} f_W \|_2^2 \geq \eps$.
 By Parseval's identity, as the characters $\chi_{M_Y^T}$ are orthonormal,
 \[
  \sum_{Y \in \cY_d} |\tilde{f}_W(M_Y^T)|^2 = \| \tilde{E}_d^{2k,k} f_W \|_2^2 \geq \eps.
 \]
 By Lemma \ref{lem:sizeY}, $|\cY_d| \leq q^{2kd}$.
 Hence, $\Ef(| q^{kd} \tilde{f}_W(M_Y^T)|^2: Y \in \cY_d) \geq \eps$.
 By Corollary \ref{cor:charbound}, $|\tilde{f}_W(M_Y^T)| \leq q^{d(d-k)}$, so
 \[
  | q^{kd} \tilde{f}_W(M_Y^T)|^2 \leq q^{2d^2}.
 \]
 Let $\rho$ be the proportion of $Y \in \cY_d$ with $|q^{kd} \tilde{f}_W(M_Y^T)| \geq \sqrt{\eps/2}$. Then
 \[
  \eps \leq \Ef(| q^{kd} \tilde{f}_W(M_Y^T)|^2: Y \in \cY_d) \leq (1-\rho) \eps/2 + \rho q^{2d^2} \leq \eps/2 + \rho q^{2d^2}.
 \]
 Hence, $\rho \geq (\eps/2) q^{-2d^2}$.

 For one $\zeta \in \{ 1, i, -1, -i \}$, at least
 $(\eps/8) q^{-2d^2}$ of all elements of $\cY_d$
 will have $\Re(\zeta \tilde{f}_W(M_Y^T)) \geq q^{-kd} \sqrt{\eps}/2$.
 As $q$ and $d$ are fixed, this is a constant
 and we can apply Lemma \ref{lem:bilinearHJapp} on such $Y$;
 here pick $a$ such that $q^{d(a-d)} \sqrt{\eps}/2 > 1$.
 Then, by Lemma \ref{lem:bil_mov_dim} (and in the notation therein),
 \begin{align*}
  1 \geq |\tilde{f}_{CD}(M_{Y_0'}^T)| \geq \Re(\zeta \tilde{f}_{CD}(M_{Y_0'}^T))
   = q^{d(k-a-d)} \sum_Y \Re( \zeta \tilde{f}_W(M_Y^T) )
   &\geq q^{d(a-d)} \sqrt{\eps}/2 > 1.
 \end{align*}
 This is a contradiction.
\end{proof}

\begin{proof}[Proof of Theorem \ref{thm:sparsity}]
 By Corollary \ref{cor:Ejbounded}, $E^{2k,k}_i f$ is $K(q, d)$-bounded.
 Proposition \ref{prop:smallonbilinear} together
 with Lemma \ref{lem:degree_d_J_vs_H} gives
 \[
  \| E^{2k,k}_i f \|^2_2 \leq K(q, d)^2 \eps
 \]
 for any $\eps > 0$ (note that this is not necessarily the same $\eps$ as
 in Proposition \ref{prop:smallonbilinear}).
 Hence,
 \[
  \Var(f) = \sum_{i=1}^d \|E_i^{2k,k}f\|^2_2 \leq (d+1) K(q,d)^2 \eps =: K' \eps.
 \]
 This shows the first assertion for $n=2k$.
 Hence, for general $n$,
 \begin{align*}
  \gauss{n}{k}^2 \Var(f) &= \gauss{n}{k} \sum_{X \in \Omega^n_k} f(X)^2 - \left( \sum_{X \in \Omega^n_k} f(X) \right)^2
      = \frac12 \sum_{X, Y \in \Omega^n_k} (f(X) - f(Y))^2 \\
      &\leq \frac12 \sum_{U \in \Omega^n_{2k}} \sum_{\substack{X, Y \in \Omega^n_k\\ X, Y \leq U}} (f(X)-f(Y))^2
      = \gauss{2k}{k}^2 \sum_{U \in \Omega^n_{2k}} \Var(f\restrictedto{U}) \leq \gauss{n}{2k} \gauss{2k}{k}^2 K' \eps.
 \end{align*}
 By Lemma \ref{lem:gaussbnd}, $\Var(f) \leq 16 K' \eps  =: K'' \eps$.
 This shows the first assertion in general.
 Finally, for $f$ Boolean, $\Var(f) = \Ef(f) \Ef(1-f)$.
 Thus, for $\Ef(f) \leq \frac12$, we obtain $\Ef(f) < 2 K'' \eps$.
\end{proof}

\section{Coefficient Bounds} \label{sec:coeff}

For a function $f$ on $J_q(n, k)$ and a flag $(A, B)$ (with $\dim(A), \codim(B) \leq k$), put
\[
 \Ef_{AB}(f) := \Ef(f(X): A \leq X \leq B).
\]
Write $\Ef_{A}(f)$ if $B = V$ and $\Ef_B(f)$ if $A = 0$.
Following Lemma \ref{lem:doubleM}, define
\[
 \mu_{AB}(f) := \sum_{\substack{C \leq A\\ B \leq D}} (-1)^{(a-c)+(b-e)} q^{\binom{a-c}{2}+\binom{b-e}{2}} \Ef_{CD}(f),
\]
where $a = \dim(A)$, $b = \codim(B)$, $c = \dim(C)$, $e = \codim(D)$.
For example, with $V=V(n, q)$ and $(P, H)$ a point-hyperplane flag,
\begin{align*}
 & \mu_{PV}(f) = \Ef_{P}(f) - \Ef(f), \\
 & \mu_{PH}(f) = \Ef_{PH}(f) - \Ef_{P}(f) - \Ef_{H}(f) + \Ef(f).
\end{align*}
The idea is that the numbers $\mu_{AB}(f)$ are actually close
to the coefficients $m_{AB}$ in Theorem \ref{thm:main}.

\begin{Proposition}\label{prop:coeffbnd}
 Suppose that $n-k \geq k \geq k_0(q, d)$. Every $1$-bounded degree $d$ function $f$ on $J_q(n, k)$ satisfies, for every $X \in \Omega^n_k$,
 \[
  \sum_{ \substack{A \leq X \leq B\\ \dim(A)+\codim(B) \leq d}} |\mu_{AB}(f)|^2 \leq c(q, d).
 \]
\end{Proposition}

Call two flags $(A, B)$ and $(C, D)$ \textit{consistent}
if $A \leq D$ and $C \leq B$.
The proof of Proposition \ref{prop:coeffbnd} is the hard part of this section and will
be postponed.
First we will use it to show the main result of this section:
only few pairwise consistent $\mu_{AB}$ are large.

\begin{Theorem}\label{thm:fewlargecoeffs}
	For a Boolean degree $d$ function $f$ on $J_q(n, k)$ and $n-k \geq k \geq k_0(q, d)$,
	the following holds for the coefficients $\mu_{AB}(f)$ (with $\dim(A) + \codim(B) \leq d$).
	\begin{enumerate}[label=(\roman*)]
	 \item There are at most $c(q, d) (n+1)^{c(q, d)}$ coefficients with $|\mu_{AB}(f)| \geq 3/4$.
	 \item There are at most $c(q, d)$ coefficients with $|\mu_{AB}(f)| \geq 3/4$ and either $A = 0$ or $B = V$.
	 \item A family of pairwise consistent flags $(A, B)$ with $|\mu_{AB}(f)| \geq 3/4$
          has size at most $c(q, d)$.
	\end{enumerate}
\end{Theorem}
\begin{proof}
 By Proposition \ref{prop:coeffbnd}, there are at most $(4/3)^2 c(q, d)$ coefficients
 $\mu_{AB}(f)$ with $|\mu_{AB}(f)| \geq 3/4$
 through some fixed subspace $X$ with $A \leq X \leq B$.
 Let $(A_1, B_1), \ldots, (A_s, B_s)$ be a family of pairwise consistent flags with $|\mu_{AB}(f)| \geq 3/4$. Then
 \begin{align*}
  &\dim\left(\sum A_i \right) \leq sd, && \codim\left(\bigcap B_i\right) \leq sd.
 \end{align*}
 Thus, for $s > (4/3)^2 c(q, d)$ and $k \geq sd$, there exists an $X$ with
 \[
  \sum A_i \leq X \leq \bigcap B_i,
 \]
 contradicting our bound above.
 This immediately shows (ii) and (iii) after enlarging $c(q, d)$.
 (Note that all flags $(A, V)$, respectively, $(0, B)$ are pairwise consistent.)

 It remains to bound the number of pairwise inconsistent flags that can occur.
 Let $(C_1, D_1), \ldots, \allowbreak (C_r, D_r)$ be a family of pairwise inconsistent flags.
 Define the $(r \times r)$-matrix $M$ by
 \[
  M_{ij} = \begin{cases}
         1 & \text{ if } C_i \leq D_j \\
         0 & \text{ otherwise.}
        \end{cases}
 \]
 As the flags are pairwise inconsistent, $M \circ M^T = I_r$.
 It is well-known that the point-hyperplane incidence matrix $C_{1,n-1}$ has $p$-rank $\rk_p(C_{1,n-1}) = \binom{n+p-2}{p-1}^h+1 \leq n^{q-1}+1$
 for $q=p^h$, $p$ prime, see \cite{Smith69}.
 Pick a basis $\cC_i$ (of points) for each $C_i$
 and a dual basis $\cD_j$ (of hyperplanes) for each $D_j$.
 Then
 \[
  M_{ij} = \prod_{P \in \cC_i} \prod_{H \in \cD_j} [P \leq H],
 \]
 where $[ P \leq H] = 1$ precisely when $P \leq H$.
 Thus, as $|\cC_i|, |\cD_j| \leq d$,
 $M$ (possibly, after deleting repeated rows or columns) is a submatrix of $C_{1,n-1}^{\otimes d^2}$. Hence, $M$
 has rank at most $(n^d+1)^{d^2(q-1)} < (n+1)^{d^3 q}$.
 By the above,
 \begin{align*}
  r &= \rk_p(M \circ M^T) \leq \rk_p(M \otimes M) = \rk_p(M)^2 \\
   &\leq \rk_p(C_{1,n-1}^{\otimes d^2})^2 < (n+1)^{2d^3 q} =: t.
 \end{align*}

 Define a graph on flags $(A, B)$ with $|\mu_{AB}(f)| \geq 3/4$
 with two flags adjacent if they are consistent. By the above,
 the standard Erd\H{o}s-Szekeres bound on Ramsey numbers \cite{ES1935} gives
 \[
  R(s, t) \leq \binom{s+t-2}{s-1},
 \]
 where $s > (4/3)^2 c(q, d)$.
 Now (i) (after enlarging $c(q, d)$ if necessary) follows.
\end{proof}

\subsection{The Proof of Proposition \ref{prop:coeffbnd}}

Let $(A, X, B) \in \Omega_a \times \Omega_k \times \Omega_{n-b}$ be a flag,
that is, $A \leq X \leq B$.
Put
\[
 \Ef^{i;X}_{AB}(f) := \Ef(f(Y): A \leq Y \leq B, \dim(X \cap Y) = k-i).
\]
If we restrict ourselves to $Y \in \Omega^n_k$ with $A \leq Y \leq B$,
then, after factoring out $A$, we work in $J_q(n-b-a, k-a)$.
In particular, if $f$ has degree $d$, then, by \eqref{eq:chard}, the restriction
to $J_q(n-b-a, k-a)$ is also at most degree $d$.
Here we first want to express $\Ef_{AB}(f)$ in terms of
the expectations $\Ef^{i;X}_{AB}(f)$.
Then we decompose this expression spectrally
in $J_q(k, k-i) \otimes J_q(n-k, i)$.
This decomposition is closely related to the \textit{centralizer algebra}
of a vertex of $J_q(n, k)$.
See Dunkl \cite{Dunkl78} for the coordinatization
used in our proof, and also Watanabe \cite{Watanabe2015}
and Huang \cite{Huang25} for more recent accounts.
For the Grassmann graph, similar to Schrijver's
SDP bound \cite{Schrijver2005}, the centralizer algebra
contains the \textit{Terwilliger algebra} \cite{Terwilliger1992}.

\begin{Lemma}\label{lem:approx}
 Suppose that $k-a, n-b-k \geq d$.
 Then there exist rational functions $H_i(x, y)$ with nonzero denominator at $(0, 0)$, only depending on $q$ and $d$ (not $n, k, a, b$),
 such that, for every degree $d$ function $f$,
 \[
  \Ef_{A B}(f) = \sum_{i=0}^d H_i( q^{a-k}, q^{b-(n-k)}) \Ef^{i;X}_{AB}(f).
 \]
\end{Lemma}
\begin{proof}
	By the preceding discussion, without loss of generality, $a=b=0$.
    Similarly, $n \geq 2k$.
	As $E_0$ is simply the projection onto $\<j\>$,
	we find $\Ef(f) = (E_0 f)(X)$.
	By Lemma \ref{lem:Eprime}, $E_0 f = E_0' f$, where
\[
 E_0' = \prod_{\substack{1 \leq j \leq d}} \frac{A_1-\theta_j I}{\theta_0 - \theta_j}.
\]
	Recall Equation \eqref{eq:grassmannrec},
\[
 A_1 A_i = b_{i-1} A_{i-1} + a_i A_i + c_{i+1} A_{i+1}.
\]
	Hence, we can write any degree $d$ polynomial in $A_1$
	as a linear combination of $A_0 = I, A_1, \ldots, A_d$.
	It remains to show that the coefficients can be chosen
	of the form $H_i(q^{-k}, q^{-n+k}) v_i^{-1}$.
As $v_ib_i = v_{i+1} c_{i+1}$,
\begin{align}
 \frac{A_1-\theta_j I}{\theta_0-\theta_j} \, \frac{A_i}{v_i} =
 \frac{c_i}{\theta_0-\theta_j} \, \frac{A_{i-1}}{v_{i-1}}
 + \frac{a_i-\theta_j}{\theta_0-\theta_j} \, \frac{A_{i}}{v_{i}}
 + \frac{b_i}{\theta_0-\theta_j} \, \frac{A_{i+1}}{v_{i+1}}. \label{eq:complicated_rec}
\end{align}
We have
\begin{align*}
 &b_i = \frac{(1-q^{i-k})(1-q^{i-n+k})}{(1-q^{-k})(1-q^{-n+k})} \theta_0,\\
 &c_i =\frac{(q^i-1)^2 q^{-n-1}}
         {(1-q^{-k})(1-q^{-n+k})} \theta_0,\\
 & a_i  =\theta_0-b_i  - c_i .
\end{align*}
Furthermore, $\theta_0=v_1$, the valency of the Grassmann graph, and
\[
 \theta_0 -\theta_j
 =\frac{(1-q^{-j})(1-q^{j-1-n})}
        {(1-q^{-k})(1-q^{-n+k})} \theta_0
    =\frac{(1-q^{-j})(1-q^{j-1} \cdot q^{-k} \cdot q^{-(n-k)})}
        {(1-q^{-k})(1-q^{-n+k})} \theta_0
\]
The formulas show that the coefficients in Equation \eqref{eq:complicated_rec}
are rational functions of $q^{-k}$ and $q^{-n+k}$.
Additionally, the denominator $(\theta_0-\theta_j)/\theta_0$ is equal
to $1-q^{-j}$ at $(0, 0)$ for $j = 1, \ldots, d$ (and nonzero).

Using the recursion above with $A_0 = I$ shows that
\[
 E_0' = \sum_{i=0}^d H_i(q^{-k}, q^{-n+k}) \frac{A_i}{v_i},
\]
where $H_i$ is rational.
Evaluating both sides at $f$ and $X$ shows the assertion
as $(E_0' f)(X) = \Ef(f)$ and \[ \frac{(A_i f)(X)}{v_i} = \Ef^{i;X}(f)\]
is the average of $f$ for vertices at distance $i$.
\end{proof}

\begin{proof}[Proof of Proposition \ref{prop:coeffbnd}]
  Let $a, b$ be nonnegative integers with $a+b \leq d$.
  Throughout the text, we will have subspaces $A, B$ with $A \leq X \leq B$,
  $\dim(A) = a$, and $\codim(B) = b$.

  \paragraph*{Step 1: The Spectral Decomposition in the Centralizer Algebra} Let $C$, respectively, $D$ be a $(k-i)$-subspace, respectively,
  $(k+i)$-subspace incident with $X$.
  Define $z_i$ by
  \[
   z_i = z_i(C, D) = \Ef( f(Y): X \cap Y = C, X+Y = D ).
  \]
  The number of choices for $Y$ is independent of
  our choice of $(C, D)$ by Lemma \ref{lem:subcnts}(ii), so
  \[
   \Ef^{i;X}_{AB}(f) = \Ef(z_i(C, D): A \leq C, D \leq B).
  \]
  Note that $z_i \in J_q(k, k-i) \otimes J_q(n-k, i)$
  as $C$ is a $(k-i)$-subspace in the $k$-space $X$
  and $D/X$ is an $i$-subspace in the $(n-k)$-space $V/X$.
  Thus,
  \[
   z_i = \sum_{j,h} (E^{k, k-i}_j \otimes E^{n-k, i}_h) z_i = \sum_{j,h} z_{ijh},
  \]
  where $z_{ijh} = (E^{k, k-i}_j \otimes E^{n-k, i}_h) z_i$.
  In particular, $z_{ijh} \in V_j^{k,k-i} \otimes V_h^{n-k,i}$.
  Similar to Equation \eqref{eq:chard}, we can write
  $z_{ijh}$ as a linear combination of weights on subspaces $A'$ of dimension $j$
  and subspaces $B'$ of codimension $h$ with $A' \leq X \leq B'$, that is,
  \[
   z_{ijh}(C, D) = \sum_{\substack{A' \leq C\\ B' \geq D}} w_{ijh}(A',B')
  \]
  with $w_{ijh} \in V^{k,j}_j \otimes V^{n-k,n-k-h}_h \cong V^{k,j}_j \otimes V^{n-k,h}_h$.

  \paragraph*{Step 2: Weights of Any Dimension}
  Next we want to lift the decomposition from flags $(A', B')$
  with $A' \leq X \leq B'$, $\dim(A') = j$ and $\codim(B') = h$ to arbitrary flags
  $(A, B)$ with $A' \leq A \leq X \leq B \leq B'$.
  For this, we put
  \begin{align*}
   w_{ijh}(A, B) := \sum_{\substack{A' \leq A\\ B' \geq B}} w_{ijh}(A', B').
  \end{align*}
  Put $w_{ijh}(A, B) = 0$ for $j > a$ or $h > b$.
  Hence, we can write $z_{ijh}(C, D)$ (and, thus, $\Ef_{A B}(f)$) as a sum of $w_{ijh}(A, B)$.
  More precisely, by Lemma \ref{lem:wt_identities},
  applied to $J_q(k, k-i)$ and $J_q(n-k, i) \cong J_q(n-k, n-k-i)$, we have
  \begin{align*}
   \Ef^{i;X}_{A,B}(f) & = \sum_{j,h} \Ef(z_{ijh}(C, D): A \leq C, D \leq B) \\
   & = \sum_{j,h}
   \left( \prod_{m=0}^{j-1} \frac{1-q^{m+(k-i)-k}}{1 - q^{m+a-k}} \right)
   \left( \prod_{m=0}^{h-1} \frac{1-q^{m+(n-k-i)-(n-k)}}{1 - q^{m+b-(n-k)}} \right) w_{ijh}(A, B) \\
   & = \sum_{j,h}
   \left( \prod_{m=0}^{j-1} \frac{1-q^{m-i}}{1 - q^{m+a-k}} \right)
   \left( \prod_{m=0}^{h-1} \frac{1-q^{m-i}}{1 - q^{m+b-(n-k)}} \right) w_{ijh}(A, B).
  \end{align*}
  By Lemma \ref{lem:approx}, we can write
  \[
   \Ef_{A B}(f) = \sum_{i=0}^d \sum_{j,h=0}^i G_{ijh}(q^{a-k}, q^{b-(n-k)}) w_{ijh}(A, B),
  \]
  where
  \[
   G_{ijh}(x, y) = H_i(x, y) \left( \prod_{m=0}^{j-1} \frac{1-q^{m-i}}{1 - q^{m}x} \right)
   \left( \prod_{m=0}^{h-1} \frac{1-q^{m-i}}{1 - q^{m}y} \right).
  \]

  \paragraph*{Step 3: M\"obius Inversion}
  For $j \leq c' \leq a$ and $h \leq d' \leq b$, summing over all
  $C'$ with $\dim(C') = c'$ and $A' \leq C' \leq A$,
  as well as, dually, summing over all $D'$ with $\codim(D') = d'$
  and $B \leq D' \leq B'$, we find
  \begin{align*}
    \sum_{C', D'} w_{ijh}(C', D') = \gauss{a-j}{c'-j} \gauss{b-h}{b-d'} w_{ijh}(A, B)
  = \gauss{a-j}{c'-j} \gauss{b-h}{d'-h} w_{ijh}(A, B).  
  \end{align*}
  By the definition of $\mu_{AB}$,
  \begin{align*}
   \mu_{AB}(f) &= \sum_{\substack{C' \leq A\\ B \leq D'}} (-1)^{(a-c')+(b-d')} q^{\binom{a-c'}{2} + \binom{b-d'}{2}} \Ef_{C' D'}(f) \\
              &=
                \sum_{\substack{C' \leq A\\ B \leq D'}} \sum_{i=0}^d \sum_{j,h=0}^i  (-1)^{(a-c')+(b-d')} q^{\binom{a-c'}{2} + \binom{b-d'}{2}}  G_{ijh}(q^{c'-k}, q^{d'-(n-k)}) w_{ijh}(C', D') \\
              &=
                \sum_{i=0}^d \sum_{j,h=0}^i w_{ijh}(A, B) \\ & \qquad \cdot \left( \sum_{c'=j}^a \sum_{d'=h}^{b}  (-1)^{(a-c')+(b-d')} q^{\binom{a-c'}{2} + \binom{b-d'}{2}}  G_{ijh}(q^{c'-k}, q^{d'-(n-k)}) \gauss{a-j}{c'-j} \gauss{b-h}{d'-h} \right)\\
              & \qquad  \qquad \qquad =: \sum_{i=0}^d \sum_{j,h=0}^i \gamma_{ijh} w_{ijh}(A, B).
  \end{align*}
  Here the $\gamma_{ijh}$ is a shorthand for the expression in the parentheses in the previous line. By Proposition \ref{prop:remainder}, for $(x, y) = (q^{-k}, q^{-n+k})$, we have
  \[
   \gamma_{ijh} = q^{-k(a-j) - (n-k)(b-h)} R_{ijh}(q^{-k}, q^{-n+k})
  \]
  for some rational function $R_{ijh}(x, y)$. By the definition, $G_{ijh}$
  only depends on $i, j, h, q, d$, where $i, j, h \leq d$.
  Proposition \ref{prop:remainder} additionally depends on $a-j \leq d$ and $b-h \leq d$.
  In particular, only finitely many $R_{ijh}$ occur.
  By Proposition \ref{prop:remainder}, $R(x,y) = P(x,y)/Q(x,y)$ for $P, Q$ polynomials
  with $Q(0,0) \neq 0$. For us, $x=q^{-k}$ and $y = q^{k-n}$ with $n \geq 2k$,
  so $P(x, y)$ tends to $P(0, 0)$, while $|Q(x, y)|$ is bounded away from $0$
  for $k$ sufficiently large. Hence, $|P(x, y)/Q(x, y)|$ is bounded.
  Let $c(q, d)$ be the maximum of this ratio over all (finitely many) $R_{ijh}$.
  Then
  \[
   |\gamma_{ijh}| \leq c(q, d) q^{-k(a-j) - (n-k)(b-h)}.
  \]
  It remains to bound $|w_{ijh}(A, B)|$, so that we can bound $|\mu_{AB}(f)|$.
  This then concludes the proof.

  \paragraph*{Step 4: Bounding Weights}
  For fixed $Y$, by Equation \eqref{eq:XvsA},
  \begin{align*}
   \sum_{\dim(C) = k-i} |w_{ijh}(C, Y)|^2 = q^{j(k-i-j)} \gauss{k-2j}{i-j} \sum_{\dim(A')=j} |w_{ijh}(A', Y)|^2
  \intertext{and}
   \sum_{\dim(A) = a} |w_{ijh}(A, Y)|^2 = q^{j(a-j)} \gauss{k-2j}{a-j} \sum_{\dim(A')=j} |w_{ijh}(A', Y)|^2.
  \end{align*}
  By Lemma \ref{lem:gaussbnd},
  \begin{align*}
   \sum_{\dim(A)=a} |w_{ijh}(A, Y)|^2
   &= \frac{q^{j(a-j)} \gauss{k-2j}{a-j}}{q^{j(k-i-j)} \gauss{k-2j}{i-j}} \sum_{\dim(C) = k-i} |w_{ijh}(C, Y)|^2 \\
   &= \frac{q^{j(a-j)} \gauss{k-2j}{a-j} \gauss{k}{k-i} }{q^{j(k-i-j)}\gauss{k-2j}{i-j}} \Ef(|w_{ijh}(C, Y)|^2)\\
   &\leq 16 q^{(a-j)(k+a)+ij} \Ef(|w_{ijh}(C, Y)|^2)\\
   &\leq c(q, d) q^{k(a-j)} \Ef(|w_{ijh}(C, Y)|^2).
  \end{align*}
  By duality, also
  \[
   \sum_{\codim(B)=b} |w_{ijh}(Y, B)|^2 \leq c(q, d) q^{(n-k)(b-h)} \Ef(|w_{ijh}(Y, D)|^2).
  \]
  Thus, combining the above with the bounds on $\gamma_{ijh}$, we find
  \[
   \sum_{A \leq X \leq B} | \gamma_{ijh} w_{ijh}(A,B)|^2 \leq c(q, d) \Ef(|w_{ijh}(C, D)|^2) = c(q, d) \Ef(|z_{ijh}(C, D)|^2).
  \]
  (The reader is reminded of the fact that $z_{ijh}$ is the orthogonal decomposition of $z_i$,
  while $w_{ijh}$ are the weights and that they only agree on pairs $(C, D)$
  with $\dim(C) = k-i$ and $\dim(D) = k+i$.)

  As $f$ is $1$-bounded, $\sum_{j,h} \Ef(|z_{ijh}(C, D)|^2) = \Ef(|z_i(C, D)|^2) \leq 1$.
  Thus, using Cauchy-Schwarz,
  \[
   \sum_{A \leq X \leq B} |\mu_{AB}(f)|^2 \leq c(q, d) \sum_{i=0}^d \sum_{j,h=0}^i \Ef(|z_{ijh}(C, D)|^2) \leq (d+1) c(q, d).
  \]
  There are only $\binom{d+2}{2}$ choices for $(a, b)$, so the assertion follows after enlarging $c(q, d)$ by a factor of $d+1$.
\end{proof}

\section{Proof of the Nisan-Szegedy Theorem} \label{sec:main}

The following is a more detailed version of Theorem \ref{thm:main}
(take $d=d'$).

\begin{Theorem}\label{thm:NSdetailed}
 Fix $d, d'$, where $d' \geq d \geq 1$, and $\eps > 0$.
 Suppose that $n \geq 2k$.
 There exist constants $c := c(q, d), k_0 := k_0(q, d, d', \eps)$ such that for every Boolean
 degree $d$ function $f$ on $J_q(n, k)$ with $k \geq k_0$ and $\Ef(f) \leq \frac12$
 there are integers $m_{AB}$, indexed by flags $A \leq B$ with $1 \leq \dim(A) + \codim(B) \leq d$,
 such that all of the following hold:
 \begin{enumerate}[label=(\roman*)]
  \item We have
  \[
	f = \sum_{\substack{A \leq B \\ 1 \leq \dim(A) + \codim(B) \leq d}} m_{AB} [A][B].
  \]
  \item Every $m_{AB}$ satisfies $|m_{AB}| \leq c$.
  \item At most $c$ coefficients are nonzero on improper flags.
  \item At most $c n^c$ coefficients are nonzero on proper flags.
  \item Put
    \[
     s_{AB} = \sum_{C \leq A, B \leq D} m_{CD},
    \]
    where $\dim(A) + \codim(B) \leq d'$.
    Then $s_{AB} \in \{ 0, 1 \}$ and
    \[
     \Ef(|f(X) - s_{AB}|^2: A \leq X \leq B) \leq \eps.
    \]
 \end{enumerate}
\end{Theorem}
\begin{proof}
 Throughout this proof, $\delta \leq \eps$ is a constant.
 At the end of the proof, we will pick $\delta$ small enough depending on $q$ and $d$.

 Write $a = \dim(A)$ and $b = \codim(B)$ for the flag $(A, B)$.
 Then $f$ restricted to all $X$ with $A \leq X \leq B$ has still degree at
 most $d$ and lives in $J_q(n-a-b, k-a)$. Hence, by Theorem \ref{thm:sparsity} and $a+b \leq d'$, for $k$ sufficiently large, we have
 \[
  \min( \Ef_{AB}(f), 1-\Ef_{AB}(f) ) < \delta.
 \]
 (Note that even though $\Ef(f) \leq \frac12$ globally, this of course
 does not have to be true locally, so we need to list both cases.)

 Let $s_{AB}$ be the nearest integer to $\Ef_{AB}(f)$.
 In particular, $s_{AB} \in \{ 0, 1 \}$ and $|\Ef_{AB}(f) - s_{AB}| < \delta$.
 Define, writing $c = \dim(C)$ and $e = \codim(D)$ as before,
 \begin{align*}
  m_{AB} &= \sum_{\substack{C\leq A\\B\leq D}} (-1)^{(a-c)+(b-e)} q^{\binom{a-c}{2}+\binom{b-e}{2}} s_{CD}.
 \intertext{ By Lemma \ref{lem:doubleM}, also }
  s_{AB} &= \sum_{\substack{C\leq A\\B\leq D}} m_{CD}.
 \end{align*}
 This shows (v) for $d=d'$. (The case $d < d'$ will be covered at the end of this proof.)
 Furthermore, as the sum is finite and $s_{AB} \in \{ 0,1 \}$, $|m_{AB}| \leq c(q, d)$, showing (ii).
 By definition,
 we have $|\mu_{AB}(f) - m_{AB}| \leq c(q, d) \delta < 1/4$.
 Thus, as $m_{AB}$ is an integer, $m_{AB} \neq 0$ implies $|\mu_{AB}(f)| > 3/4$.
 Also note that $m_{0V} = 0$ as $\Ef(f) \leq 1/2$ (so $1 \leq a+b$ is fine).
 Now Theorem \ref{thm:fewlargecoeffs} implies (iii) and (iv).

 It remains to show that (i) holds.
 Put
 \[
  h = \sum_{A \leq B} m_{AB} [A][B],
 \]
 where $1 \leq \dim(A) + \codim(B) \leq d$.
 Note that $h$ has degree $d$ and is integer valued. Put $g = f - h$.
 Our goal is to show that $g = 0$.

 Next we want to estimate $\Ef_{AB}((h-s_{AB})^2)$. Consider a flag $(C, D)$.
 We want to determine the contribution of $m_{CD} [C][D]$ in the definition of $h$ to this expectation.
 If $C \leq A$ and $B \leq D$ hold, then the contribution of all these terms together to $h$ is exactly $s_{AB}$
 by definition, so $0$ to $\Ef_{AB}((h-s_{AB})^2)$.
 If $A \nleq D$ or $C \nleq B$, that is, $(A, B)$ and $(C, D)$ are inconsistent, then $[C][D](X) = 0$
 for $A \leq X \leq B$, so we can ignore these terms too.

 It remains to bound the contribution of flags $(C, D)$ consistent with $(A, B)$
 that do not satisfy $C \leq A$ and $B \leq D$.
 Write $a = \dim(A)$, $b = \codim(B)$, $r = \dim(A+C)-a$, and $t = \dim(B) - \dim(B \cap D)$. Count the number of $(k-a)$-subspaces $X'$ in $B/A$ and how many of
 them satisfy $(A+C)/A \leq X' \leq (B \cap D)/A$.
 By Lemma \ref{lem:gaussbnd},
 \begin{align*}
  \Ef_{AB}([C][D]) &= \gauss{n-a-b-r-t}{k-a-r} \gauss{n-a-b}{k-a}^{-1}\\
  &\leq 4 q^{-r(n-k-b) - t(k-a) + rt} \leq 4 q^{-r(n-k-d) - t(k-d) + rt}.
 \end{align*}
 If $C \leq A$ holds, but not $B \leq D$,
 then $r = 0$ and $t \geq 1$, so $\Ef_{AB}([C][D]) \leq 4 q^{d-k}$.
 By Theorem \ref{thm:fewlargecoeffs}, there are at most $c(q, d)$ such flags.
 Hence, this contributes at most $4 c(q, d) q^{d-k}$.
 By duality, the same holds if $B \leq D$, but not $C \leq A$.

 If neither $C \leq A$ nor $B \leq D$, then $r, t \geq 1$.
 Hence, as $a,b,r,t \leq d$, $\Ef_{AB}([C][D]) \leq 4 q^{3d^2-n}$.
 By Theorem \ref{thm:fewlargecoeffs}, there are at most $c(q, d) n^{c(q, d)}$ such flags. As $n \geq 2k$, for $k$ sufficiently large, we have $n^{c(q, d)} q^{-n} \leq q^{-k}$.

 Hence, after increasing $c(q, d)$ by a factor of $8 q^{3d^2}$,
 the probability that $h(X) \neq s_{AB}$ for $A \leq X \leq B$ is
 at most $c(q, d) q^{-k}$.
 By Proposition \ref{prop:coeffbnd},
 for any $X$ at most $c(q, d)$ nonzero terms contribute to the value of $h(X)$.
 As their coefficients are bounded too by (ii), $h$ is $c(q, d)^2$-bounded.
 Thus,
 \begin{align}
  \Ef_{AB}((h-s_{AB})^2) \leq (c(q,d)^2+1)^2 c(q, d) q^{-k}.\label{eq:probdiff}
 \end{align}
 Again, enlarge $c(q, d)$ by a factor of $(c(q,d)^2+1)^2$.
 Then, using $(u-v)^2 \leq 2u^2 + 2v^2$ and the linearity of expectation,
 \begin{align*}
  \Ef_{AB}(g^2) &= \Ef_{AB}( ((f-s_{AB})-(h-s_{AB}))^2 ) \\
  &\leq 2 \Ef_{AB}( (f-s_{AB})^2) + 2 \Ef_{AB}( (h - s_{AB})^2) < 2\delta + 2 c(q, d) q^{-k}.
 \end{align*}
 By Proposition \ref{prop:globalHC}, using that $g$ is integer valued,
 \[
  \| g \|_2^2 \leq \| g \|_4^4 \leq c(q, d) (2\delta + 2 c(q, d) q^{-k}) \| g \|_2^2.
 \]
 For $\delta$ sufficiently small and $k_0$ sufficiently large, the factor
 of $\| g \|^2_2$ is less than $1$.
 Thus, $g = 0$. This shows (i).

 We still need to show (v) for general $d'$.
 Equation \eqref{eq:probdiff}
 works for any flag with $a+b \leq d'$ (with a different constant depending on $d'$ instead of $d$).
 As $f=h$ is Boolean by (i), the $s_{AB}$ are also Boolean.
\end{proof}

\section{Degree Two}\label{sec:degreetwo}

Here we want to characterize Boolean degree $2$
functions in $J_q(n, k)$ for $n-k$ and $k$ sufficiently large.
In particular, we want to prove Theorem \ref{thm:maindeg2}
which states that such a function has the form
\[
 \cJ + \sum_{(P,H) \in \cF} [P][H]
\]
for some (small) set of point-hyperplane flags $\cF$.

By Theorem \ref{thm:NSdetailed}, we only have flags
of types $[P]$, $[L]$, $[C]$, $[H]$, and $[P][H]$ occurring,
where $P$ is a point, $L$ a line, $C$ a coline, $H$ a hyperplane.
Furthermore, all the coefficients $s_{AB}$ are in $\{ 0, 1\}$.
As always, we assume that $\Ef(f) \leq \frac12$,
so that, by Theorem \ref{thm:sparsity}, $s_{0V} = 0$.
Write $m_{A} = m_{AV}$ and $m_{B} = m_{0B}$,
$m_P = s_P$ and
\begin{align}
 m_L = s_L - \sum_{P \leq L} s_P. \label{eq:line}
\end{align}
Call a subspace $A$ \textit{nonzero}, \textit{positive},
respectively, \textit{negative} if $m_A \neq 0$, $m_A > 0$,
respectively, $m_{A} < 0$.
Later we shall use the analogous convention for flags $(A, B)$ and $m_{AB}$.
The equation shows that a positive line $L$ does not contain
a positive point (i.e., $s_L = m_L$),
and that every negative line $L$ contains exactly $s_L-m_L$ positive points.

The next lemma describes functions where all nonzero
subspaces are points and lines.

\begin{Lemma}\label{lem:puredegree2}
 Suppose that $g$ is a Boolean function on all
 subspaces of $V = V(\ell, q)$ of the form
 \[
  g(X) = \sum_P m_P [P \leq X] + \sum_L m_L [L \leq X].
 \]
 Let $S$ denote the span of the nonzero lines.
 Then the following holds:
 \begin{enumerate}[label=(\roman*)]
  \item Unless $g = [Q]$ for some point $Q$, every positive point
      lies in $S$.
  \item We have at most $q+1$ positive points.
  \item We have $\dim(S) \leq 4q+6$.
 \end{enumerate}
\end{Lemma}
\begin{proof}
  For (i), suppose that there exists a positive point $Q$ not in $S$.
  Then $g(R+Q) \geq g(R) + m_Q = g(R) + 1$ for all $R \leq S$.
  Thus, $g(R) = 0$. In particular, $m_P = 0$ and $m_L = 0$ for all $P, L \leq S$.
  This shows (i).

  For $\ell \in \{ 0, 1\}$, the assertions are trivial, so assume $\ell \geq 2$.
  Let $a$ be the number of positive points
  and let $b$ be the number of lines $L$ with $s_L=1$.
  By Equation \eqref{eq:line}, as each point lies in $[\ell-1]$ lines,
  \begin{align*}
   g(V) &= \sum_P m_P + \sum_L m_L = (a + b) - \sum_{L} \sum_{P \leq L} m_P \\
   &=  (a+b) - [\ell-1] a = -([\ell-1]-1)a + b.
  \end{align*}
  Hence, summing over all hyperplanes $H$ gives
  \begin{align*}
   [\ell] \geq \sum_H g(H) &= \sum_H \left( \sum_{P \leq H} m_P + \sum_{L \leq H} m_L \right)
   = \sum_H \left( \sum_{P \leq H} -([\ell-2]-1) m_P + \sum_{L \leq H} s_L \right) \\
   &= -[\ell-1] ([\ell-2]-1) a + [\ell-2] b = [\ell-2] g(V) + q^{\ell-2} a \geq q^{\ell-2} a.
  \end{align*}
  Hence,
  \begin{align}
    a \leq \left\lfloor \frac{[\ell]}{q^{\ell-2}} \right\rfloor \leq q+1. \label{bnd:a}
  \end{align}
  This shows (ii).

  \medskip

  It remains to bound the dimension of the span of nonzero lines.


  \smallskip

  If $a=0$, then all coefficients of $g$ are nonnegative.
  Hence, we have at most one nonzero line.

  \smallskip

  If $a \geq 1$, let $R$ denote the span of all positive points.
  By the above, $\dim(R) \leq q+1$.
  For any two positive lines $L_1$ and $L_2$,
  there must be a negative line in $L_1+L_2$ as otherwise $g(L_1+L_2) \geq m_{L_1} +m_{L_2} \geq  2$.
  Hence, as all negative lines contain a positive point,
  there is a positive point in $L_1+L_2$.

  Each negative line not in $R$ meets $R$ in a unique positive point $Q$.
  Let $S_Q$ denote the span of the negative lines through $Q$.
  We claim that $\dim(S_Q) \leq \dim(R) + 3$.
  Indeed, suppose that there are negative lines $K_1, K_2, K_3, K_4$
  through $Q$ such that $\dim(R + K_1 + K_2 + K_3 + K_4) = \dim(R)+4$.
  Then any subspace of $K_1 + K_2 + K_3 + K_4$ meets $R$ either trivially
  or in $Q$. Furthermore, $K_1 + K_2$ must contain a positive line $L_1$
  as otherwise $g(K_1 + K_2) \leq m_Q + m_{K_1} + m_{K_2} \leq -1$.
  Similarly, $K_3 + K_4$ must contain a positive line $L_2$.
  But by construction $L_1 + L_2$ is disjoint from $R$,
  contradicting our observation above.

  Now let $S'$ denote the span of all negative lines.
  Then $\dim(S') \leq \dim(R) + 3 (q+1) \leq 4(q+1)$.
  All coefficients outside of $S'$ come from positive lines.
  As $g(V) - g(S') \leq 1$, there is at most one such line.
  Hence, $\dim(S) \leq 4q+6$, showing (iii).
\end{proof}

Now we can prove Theorem \ref{thm:maindeg2}.

\begin{proof}[Proof of Theorem \ref{thm:maindeg2}]
  Pick $k_0(q)$ large enough, so that we can apply Theorem \ref{thm:NSdetailed}
  with $d=2$ and $d' = \max( 2c(q, 2), 20q )$.

  Let $S$ be the span of all nonzero points and lines.
  By Theorem \ref{thm:NSdetailed}(iii), there are at most
  $c(q, 2)$ nonzero improper flags. Thus, $\dim(S) \leq 2c(q, 2)$.
  Let $g_S$ be the function on all subspaces of $S$ defined by
  \[
   g_S(Y) = \sum_{P} m_P [P \leq Y] + \sum_{L} m_L [L \leq Y] = s_{YV}.
  \]
  By Theorem \ref{thm:NSdetailed}(v), $s_{YV} \in \{0,1\}$,
  so $g_S$ is Boolean.
  By $k_0(q) \geq \dim(S)$, for all subspaces $Y$ of $S$
  there exists a $k$-subspace $X$ of $V(n, q)$ with $X \cap S = Y$.
  By Lemma \ref{lem:puredegree2}(iii), $\dim(S) \leq 4q+6$.
  Dually, let $T$ be the intersection of all nonzero hyperplanes
  and colines. Then $\codim(T) \leq 4q+6$.

  For a point $P$ and a hyperplane $H$ with $P \leq H$,
  Theorem \ref{thm:NSdetailed}(v) yields
  \[
   m_{PH} = s_{PH} - m_P - m_H.
  \]
  Thus, $(P, H)$ is positive if and only if $s_{PH} = 1$
  and $m_P = m_H = 0$; $(P, H)$ is negative only if
  at least one of $m_P$ or $m_H$ is positive.

  We want to show that for each positive point $P$
  there is at most one hyperplane $H$ with $T \nleq H$
  such that $(P, H)$ is negative. Suppose to the contrary
  that there are two such hyperplanes $H_1$ and $H_2$.
  Put $C = H_1 \cap H_2$. By the definition of $T$,
  all nonzero hyperplanes and colines contain $T$.
  Hence, $m_{H_1} = m_{H_2} = m_C = 0$.
  As $(P, H_1)$ and $(P, H_2)$ are negative,
  $s_{PH_1} = s_{PH_2} = 0$.
  By Theorem \ref{thm:NSdetailed}(v),
  \begin{align*}
   0 \leq s_{PC} &= m_P + \sum_{H \geq C} (m_H + m_{PH}) \\
   &= 1 + \sum_{H \geq C} (s_{PH} - 1) \leq 1 + (s_{PH_1}-1) + (s_{PH_2}-1) = -1.
  \end{align*}
  This is a contradiction.
  The same holds for the dual statement.

  Let $\tilde{S}$ be the span of $S$ and the points occurring
  in $m_{PH}$ with $(P, H)$ negative. Dually, let $\tilde{T}$
  be the intersection of $T$ and the hyperplanes occurring in
  $m_{PH}$ with $(P, H)$ negative.
  By Lemma \ref{lem:puredegree2}(ii), $S$ has at most $q+1$
  positive points.
  Dually, $T$ has at most $q+1$ positive hyperplanes.
  Thus,
  \[
   \dim(\tilde{S}) + \codim(\tilde{T}) \leq \dim(S) + \codim(T) + 2(q+1) \leq 20q.
  \]
  Define $\cJ(X)$ by
  \[
   \cJ(X) = \sum_{\substack{A \leq \tilde{S}\\ B \geq \tilde{T}}} m_{AB} [A][B](X) = s_{X \cap \tilde{S}, X+\tilde{T}}.
  \]
  By Theorem \ref{thm:NSdetailed}(v), $\cJ$ is Boolean.
  By definition, it is a junta of dimension at most $20q$.
  As this includes all the nonzero improper flags and the
  proper negative flags $(P, H)$, $f - \cJ$ is a sum of
  point-hyperplane flags with coefficient one.
\end{proof}

It remains to discuss the sharpness of the bound of $20q$ for the size of the junta.
Here we will give one example that demonstrates that
the bound is linear in $q$. We do not know what the exact asymptotic behavior should be.

\begin{Example}\label{ex:bndlinear}
Pick $q+1$ hyperplanes $H_1, \ldots, H_{q+1}$ and a line $L$ in general position, that is,
\[
 \codim\left( \bigcap_i H_i \right) = q+1,
\]
and $H_i \cap L \neq H_j \cap L$ for all $i \neq j$.
Let $P_i$ denote the point $H_i \cap L$.
Define
\[
 f = \sum_{i=1}^{q+1} ([P_i] - [P_i][H_i]) - (q+1)[L].
\]
One can easily verify that $f$ satisfies the conditions
of Theorem \ref{thm:maindeg2} and is a $(q+3)$-junta
(with $f(X)$ depending on $X \cap L$ and $X + \bigcap_{i=1}^{q+1} H_i$).
It is not hard to see that it is not a $(q+2)$-junta.
\end{Example}

\noindent
It appears that there are heaps of families
for which the junta-part grows linearly in $q$.

\section{Small Families}

Recall that $L < [n-k]/[k-d+1]$.
Here we show Theorem \ref{thm:smallfamilies}, that is,
a Boolean degree $d$ family $\cF$ of size less than $L \gauss{n-d}{k-d}$
has a characteristic function of the form
  \[
    0, \qquad [A], \qquad [B], \qquad [A] + [B],
  \]
where $\dim(A) = \codim(B) = d$ and $A \nleq B$.

\begin{proof}[Proof of Theorem \ref{thm:smallfamilies}]
  Write $f$ for the characteristic function.
  By Lemma \ref{lem:gaussbnd} and $|\cF| < L \gauss{n-d}{k-d}$,
  we have $\Ef(f) < 1/2$ for $k$ sufficiently large.

  For a flag $(A, B)$, write $a = \dim(A)$ and $b = \codim(B)$.
  The number of $X \in \Omega^n_k$ with $A \leq X \leq B$ is
  \begin{align}
   \gauss{n-a-b}{k-a} \geq \gauss{n-a-b}{k-a-b} = \gauss{n-a-b}{n-k} \label{eq:sf1}
  \end{align}
  with equality if and only if either $b=0$ or $a=n-2k=0$.
  If $a+b < d$, then, by Equation \eqref{eq:sf1},
  \begin{align}
   \gauss{n-a-b}{k-a} \geq \gauss{n-d+1}{k-d+1} = \frac{[n-d+1]}{[k-d+1]} \gauss{n-d}{k-d} > 2 L \gauss{n-d}{k-d} \label{eq:sf2}
  \end{align}
  for $k$ sufficiently large.
  If $a+b=d$ and $1 \leq a \leq d-1$, then, by Equation \eqref{eq:sf1},
  \begin{align}
   \gauss{n-a-b}{k-a} = \gauss{n-d}{k-a} \geq \gauss{n-d}{k-d+1} = \frac{[n-k]}{[k-d+1]} \gauss{n-d}{k-d} > L \gauss{n-d}{k-d}. \label{eq:sf3}
  \end{align}

  Apply Theorem \ref{thm:NSdetailed} with $d=d'$ and $\eps = 1/2$.
  Pick $(A, B)$ such that $a+b$ is minimal among all flags with $m_{AB} \neq 0$.
  By the definition of $s_{AB}$, then $s_{AB} = m_{AB}$.
  Thus, by Theorem \ref{thm:NSdetailed}(v), $s_{AB} = 1$
  and at least $1/2$ of all $X \in \Omega^n_k$ with $A \leq X \leq B$
  are in $\cF$. By Equation \eqref{eq:sf2}, we have $a+b=d$.
  Hence, as we cannot have flags with $a+b>d$,
  all flags $(C, D)$ with $m_{CD} \neq 0$ have $s_{CD} = m_{CD} = 1$.
  Thus, $\cF$ is a disjoint union of flags $(A,B)$ with $a+b=d$.
  By Equation \eqref{eq:sf3}, proper flags are too large.
  Hence, $\cF$ is a disjoint union of improper flags
  and we have shown the assertion.
\end{proof}

\begin{Remark} \label{rem:method}
In the proof we used the trick that if we take
a flag $(A, B)$ with $m_{AB} \neq 0$ and $a+b$ minimal,
then $m_{AB} = s_{AB} = 1$. We will repeat this trick
several times in Section \ref{sec:apps}.
\end{Remark}

In Remark 4.5 of \cite{KMW}, Kiermaier, Mannaert, and Wassermann
asked for the minimum size of a nonempty family of degree at most $d$.
They denote this number by $m_q(n, k, d)$.
Taking $L=1$ in Theorem \ref{thm:smallfamilies} shows that
for $q, d$ fixed and $n-k, k$ sufficiently large, we have
\begin{align}
 m_q(n,k,d) = \gauss{n-d}{k-d}.\label{eq:smallest}
\end{align}
We believe that this is true in general.

\section{Applications}\label{sec:apps}

Here we give the short applications that we have announced in the introduction.
Each of these likely deserves their own separate investigation.

\subsection{Intersecting Families} \label{sec:EKR}

Theorem \ref{thm:main} immediately gives the classification result for the largest
$t$-intersecting families by Tanaka \cite{Tanaka2006} (for $k$ large enough).

\begin{Corollary}\label{cor:VSint}
 Let $n \geq 2k$.
 For $k$ sufficiently large, a $t$-intersecting family $\cF$
 of size $\gauss{n-t}{k-t}$ is one of the following:
  \begin{enumerate}[label=(\roman*)]
   \item The family $\cF$ consists of all $k$-subspaces that contain some fixed $t$-subspace.
   \item We have $n=2k$ and the family $\cF$ consists of all $k$-subspaces
   that are contained in a fixed $(2k-t)$-subspace.
  \end{enumerate}
\end{Corollary}
\begin{proof}
 Frankl and Wilson showed in \cite{FW86} that $|\cF| = \gauss{n-t}{k-t}$
 only if its characteristic function $f$ has at most degree $t$.
 Thus, Theorem \ref{thm:smallfamilies} with $L=1$ yields the assertion.
\end{proof}

\subsection{Non-Existence of Low Degree Designs}

In classical combinatorial design theory, a $t$-$(n, k, \lambda)$ design
is a family $\cD$ of $k$-uniform sets in $\{ 1, \ldots, n\}$
such that each $t$-subset of $\{ 1, \ldots, n\}$
lies in precisely $\lambda$ elements
of $\cD$. This naturally generalizes to $J_q(n, k)$
where a $t$-$(n, k, \lambda)$ design is a family $\cD$
of $k$-subspaces such that each $t$-subspace is in precisely
$\lambda$ elements of $\cD$. See \cite{BKW2018} for details.
The structure of the eigenspaces
of $J_q(n, k)$ makes it clear that $t$-designs in $J_q(n, k)$ are precisely
the Boolean functions $f$ orthogonal to $V_1^{nk} + \cdots + V_t^{nk}$,
also see \cite{Delsarte76a}.
Here we show that already for $t=1$ this notion is incompatible with $f$ being a
Boolean degree $d$ function.
The following is Theorem \ref{thm:nodesigns} rephrased.

\begin{Theorem}\label{thm:nodesigns_detailed}
 Fix $d \geq 2$.
 There exists a constant $k_0 := k_0(q, d)$ such that
 for all $n-k \geq k \geq k_0$ a $1$-design Boolean degree $d$ function $f$
 on $J_q(n, k)$ is constant.
\end{Theorem}
\begin{proof}
  Suppose that $f$ is a Boolean degree $d$ function and a $1$-design.
  Put $\alpha = \Ef(f)$. Without loss of generality, $\alpha \leq 1/2$.
  We want to show that $\alpha = 0$.

  As $f$ is a $1$-design, $E_1^{nk} f = 0$. That is, each point $P$
  lies in the same number of $k$-subspaces $X$ with $f(X) = 1$. Hence,
  \begin{align*}
    \Ef(f [P]) = \Ef(f) \Ef([P]) = \alpha \Ef([P]) &= \alpha \gauss{n-1}{k-1} \gauss{n}{k}^{-1} = \alpha \frac{[k]}{[n]} \leq 4\alpha q^{-(n-k)}.
    \intertext{Dually, for a hyperplane $H$,}
    \Ef(f [H]) & \leq 4\alpha q^{-k}.
  \end{align*}
  By Theorem \ref{thm:main}, we can write
  \[
   f = \sum_{A \leq B} m_{AB} [A][B],
  \]
  where $\dim(A)+\codim(B) \leq d$, $|m_{AB}| \leq c = c(q, d)$,
  at most $c n^c$ nonzero coefficients on proper flags, and
  at most $c$ nonzero coefficients on improper flags.

  For a proper flag $(A, B)$, pick a point $P \leq A$.
  As $0 \leq f[A][B] \leq f[P]$,
  \[
   \Ef(f [A][B]) \leq \alpha \Ef([P]) \leq 4 \alpha q^{-(n-k)}.
  \]
  For an improper flag $(A, B)$, either pick a point $P \leq A$
  or a hyperplane $H \geq B$. As $n-k \geq k$,
  \[
   \Ef(f [A][B]) \leq 4\alpha q^{-k}.
  \]
  As $f^2 = f$, we find
  \[
   \alpha = \Ef(f^2) = \sum_{A,B} m_{AB} \Ef(f [A][B]) \leq \sum_{A,B} |m_{AB}| \Ef(f [A][B]) \leq 4 c^2  (n^c q^{-(n-k)} + q^{-k}) \alpha.
  \]
  For $k$ sufficiently large, the factor of $\alpha$ on the right-hand side
  is less than $1$, so $\alpha = 0$.
\end{proof}

This statement is not true for small parameters.
For instance, Subsection 5.1 in \cite{DBDIM2023} contains
a counterexample for $J_q(6, 3)$ and $d=3$.

\subsection{Permutation Groups}

Here we prove Theorem \ref{thm:irreducible},
that is, we give a structural statement
on all subgroups $G$ of $P\Gamma{}L(n, q)$
that have as many orbits on $d$-spaces
as on $k$-spaces.

\begin{proof}[Proof of Theorem \ref{thm:irreducible}]
 Let $\cO_1, \cO_2, \ldots, \cO_m$ denote the orbits of
 $G$ on $\Omega^n_k$, where $m$ is the number of orbits
 and $|\cO_i| \leq |\cO_j|$ for $i \leq j$.
 A standard argument based on Block's Lemma \cite{Block1967}
 shows that each orbit $\cO_i$ has a Boolean
 degree $d$ function as its characteristic function $f_i$.
 For instance, see Appendix A of \cite{DBDIM2023}.
 We assume throughout that $m \geq 2$ as otherwise
 the assertion follows immediately.

 \paragraph*{$G$ irreducible}
 First we show that $G$ is point-transitive.
 Apply Theorem \ref{thm:NSdetailed} to $f_1$
 with $d=d'$ and $\eps = 1/4$. We have
 \[
  s_{AB} = s_{A^gB^g} \qquad \text{and} \qquad m_{AB} = m_{A^gB^g}
 \]
 for all $g \in G$. Let $\cP$ be the set of points
 that are contained in some $A$ with $m_{AB} \neq 0$.
 Without loss of generality, $\cP$ is not empty
 (otherwise, argue in the dual space).
 Hence, as $G$ is irreducible, the $\cP$ span $V$.
 Furthermore, by Theorem \ref{thm:NSdetailed},
 $|\cP| \leq 2 c n^c [d]$.
 Pick $k$ independent points of $\cP$
 and let $X$ be their span.
 Then $|X^G| \leq |\cP|^k \leq (2 c n^c [d])^k$.
 But $X^G$ has degree $d$,
 so Equation \eqref{eq:smallest} yields
 \[
  (2 c n^c [d])^k \geq |X^G| \geq \gauss{n-d}{k-d} \geq q^{(k-d)(n-k)}.
 \]
 Both inequalities contradict each other for $n$ sufficiently large.

 Next we show that $m=1$.
 As $f_1$ is $G$-invariant and $G$ is point-transitive,
 $f_1$ is a $1$-design.
 By Theorem~\ref{thm:nodesigns}, $f_1$ is constant,
 so $m=1$.

 \paragraph*{$G$ reducible}
 Part (1) is implicit in the argument that $f_i$ has degree $d$.
 It remains to show Part (2).
 By Theorem \ref{thm:main}, $\Ef(f_1 + \cdots + f_{m'}) \leq C(q, d) q^{-k}$
 or $\Ef(f_1 + \cdots + f_{m'}) \geq 1- C(q, d) q^{-k}$ for any integer $m'$, where $1 \leq m' \leq m$.
 As $\sum \Ef(f_i) = 1$, for $n$ sufficiently large,
 the second case has to occur for some smallest $m'$
 and we find that $\Ef(f_{m'}) \geq 1 - 2C(q, d) q^{-k}$.
 In particular, for $k$ sufficiently large, $m'=m$ and the large orbit is unique.
\end{proof}

\subsection{Approximate Certificate Complexity} \label{subsec:acc}

Here we give a very simple version of certificate complexity on $J_q(n, k)$.
As always, we write $a=\dim(A)$ and $b=\codim(B)$.

\begin{Proposition}\label{prop:ACC}
 Fix $d \geq 1$ and $\eps > 0$. Let $n \geq 2k$.
 There exists a constant $k_0 := k_0(q, d, \eps)$
 such that for all $n-k \geq k \geq k_0$
 a Boolean degree $d$ function $f$ on $J_q(n, k)$ with $\Ef(f) \leq 1/2$
 has the following property: for every $X$ with $f(X)=1$ there exists a flag
 $(A, B)$ with $A \leq X \leq B$ with $a+b \leq d$
 such that
 \[
  \Ef_{AB}(f) \geq 1 - \eps.
 \]
\end{Proposition}
\begin{proof}
 As $f(X)=1$, by Theorem \ref{thm:NSdetailed}(i) there exists a flag $(A, B)$
 with $A \leq X \leq B$ and $m_{AB} \neq 0$.
 Choose such a flag $(A, B)$ with $a+b$ minimal.
 By the definition of $s_{AB}$, we have $s_{AB} = m_{AB}$.
 By Theorem \ref{thm:NSdetailed}(v), $s_{AB} = 1$ and
 \[
  1 - \Ef_{AB}(f) = \Ef_{AB}((f-1)^2) \leq \eps. \qedhere
 \]
\end{proof}

\section{Future Work}

Here we describe some directions for future work.
Firstly, potential improvements on the existing results.
Secondly, possible extensions of our applications.
Thirdly, possible generalization of our results
to other domains. Of course one can always take linear combinations
and variations of these problems.

\subsection{Potential Improvements}

Our main theorem, Theorem \ref{thm:main}, gives an example for how a
Nisan-Szegedy theorem on $J_q(n, k)$ should look, but the parameter range
seems to be far from optimal. In light of what we know for the
degree $1$ case, it seems reasonable to conjecture the following.

\begin{Conjecture}\label{conj:betterbnds}
  Fix $q, d, k$ with $k \geq 2d$. Let $n \geq 2k$.
  Then there exists a constant $n_0(q, d, k)$
  such that the conclusion of Theorem \ref{thm:main} holds
  for all $n \geq n_0(q, d, k)$.
\end{Conjecture}

It would be already interesting to give better bounds on the
constants $c(q, d)$ and $k_0(q, d)$ in Theorem \ref{thm:main}.
Similar questions can be asked for degree two
(Theorem \ref{thm:maindeg2}) and for small families (Theorem \ref{thm:smallfamilies}).

One cannot hope for anything better than $k \geq 2d$
as for smaller $k$ free constructions exist: for example,
for $d \leq k \leq 2d-1$,
let $\cD$ be a family of pairwise disjoint $d$-spaces.
Then
\[
 \sum_{D \in \cD} [D]
\]
is a Boolean degree $d$ function on $J_q(n, k)$.
It is well-known, for instance, see \cite{Beutelspacher75},
that we can guarantee $|\cD| \geq q^{n-d}$.
This suggests that the part of the conclusion of Theorem \ref{thm:main},
stating that the number of improper flags is bounded by $c(q, d)$,
is not always true.
Also recall that the examples for $n=2k=4d$ might be different from the general case.
As discussed in the introduction,
there are plenty of examples for $(n, k, d) = (4, 2, 1)$ and there
is also an example for $J_q(8, 4)$ and $d=2$, see \cite{DBDIM2023}.

For Theorem \ref{thm:maindeg2}, it seems feasible to determine
the junta more precisely. Already giving better bounds on its size
might be interesting.

\begin{Problem}
 Give a more precise description of the junta in Theorem \ref{thm:maindeg2}.
\end{Problem}

It seems that the variant of our results for permutation groups,
Theorem \ref{thm:irreducible}, is already valid for $n \geq 2k$
and $k \geq d+2$, using the methods from \cite{BP2008}.
Maybe this can be seen as evidence for Conjecture \ref{conj:betterbnds}.
For this more restricted problem, it might be also feasible
to obtain a more precise statement.

It seems plausible that a stability result of Theorem \ref{thm:main},
so a Kindler-Safra type theorem \cite{KS2002}, can be deduced with standard techniques.
This is outside the scope of the present work, but it would
be well-motivated in the context of potential applications.

\subsection{Further Applications}

Here we expand on our small applications in Section \ref{sec:apps}.

\paragraph*{Extremal Set Theory}
The use of Boolean function analysis has been extremely
successful in extremal set theory, for instance, see \cite{DF2009}.
The same should be investigated for $J_q(n, k)$.
Our (limited) proof of Tanaka's
classification result in Corollary \ref{cor:VSint} hints at this option.
The existing results work well in the regime of $n, k$ fixed and $q$ large,
for example, see \cite{IK2026}, while our methods here work well
for $q$ fixed and $n-k$, $k$ large. Thus, these will complement each other nicely.

With respect to more precise mathematics,
the situation of Theorem \ref{thm:nodesigns} is rather special.
Maybe all exceptions for $k \geq 2d$ could be classified.
Maybe just limited to codes.

\paragraph*{Complexity Measures}
As mentioned above, theoretical computer science has a long list
of complexity measures and these can be investigated for various domains, see \cite{DFLLV2026}.
In particular, in many classical domains one can show that various complexity measures
are polynomially related.
Proposition \ref{prop:ACC} gives an idea of what one can show for Grassmann graphs.
Initial investigations suggest that, unlike in more classical domains,
natural definitions\footnote{%
Of course what we consider a natural definition might turn out to be the wrong definition.}
for complexity measures on Grassmann graphs are,
generally speaking, not polynomially related.
Our structural results give a starting point for further investigations.

\subsection{Other Domains and Generalizations}

Questions of similar nature can be considered for various structures.
Here we give some suggestions for what might be interesting.

\paragraph*{Polar Spaces \& Finite Buildings}
The vector space $V(n+1, q)$ is naturally associated with
finite spherical buildings of type $A_{n}$ and Coxeter groups of the same type.
See \cite{DBMM2022} for a brief introduction.
Equip $V(n+1, q)$ with a nondegenerate quadratic or sesquilinear form.
Restrict yourself to subspaces of $V(n+1, q)$ that are totally singular
or totally isotropic with respect to the chosen form.
Then we have a polar space that is associated with buildings of type $B_m/C_m$
or $D_m$ and the corresponding Coxeter groups.
Our techniques developed here should carry over,
but a detailed investigation is outside the scope of this document.
Subtle details are different. For instance, polar spaces
can have reasonably large sets of pairwise noncollinear points $\cO$,
so-called \textit{(partial) ovoids}. For such a set $\cO$,
\[
 \sum_{P \in \cO} [P]
\]
is a Boolean degree $1$ function. This behavior is different from
what happens for small families in $J_q(n, k)$ by Theorem \ref{thm:smallfamilies}.
The degree $1$ case has already been investigated by several authors \cite{FI2019,DBD2020,DBDR2025}.

More generally, buildings are not defined on elements of
a fixed type such as $k$-dimensional subspaces of $V(n, q)$,
but maximal flags. Similarly to how problems on intersecting
families have been generalized to this setting, see \cite{DBMM2022,HLM2026,IMM2018},
we can also ask about a general theory of Boolean function analysis,
including Nisan-Szegedy type theorems, that works uniformly across
all finite spherical buildings.

\paragraph*{Permutation Groups}
Permutation groups are another natural domain to consider.
There are results for $Sym(n)$, so why not, for instance,
for $GL(n, q)$, $PGL(n, q)$, or $P\Gamma{}L(n, q)$? Again,
for intersecting families, the study of other permutation groups
has been very fruitful; for instance, the largest intersecting families in
$2$-transitive permutation groups have been investigated \cite{MS2021,MST2016}.

\paragraph*{M\"obius Inversion}
A different approach for thinking about
potential generalizations of our results is to think about our methods.
For instance, $V(n, q)$, for $q$ fixed, gives a family of ranked lattices
of unbounded rank.
A key step in our classification result is M\"obius inversion
and that works in all finite lattices.
Other aspects of our proof seem to work in some lattices.
There might be an overarching concept in lattice or matroid theory
that characterizes when a certain characterization of
Boolean degree $d$ functions holds.

\paragraph*{Distance-Regular Graphs \& Association Schemes}
In a similar spirit as the previous paragraph, one might notice
that the theory of distance-regular graphs and association schemes
has been very helpful in our classification result.
In particular, the centralizer algebra and its closely related Terwilliger algebra
appear to be a useful tool in the study of low degree Boolean functions.
One might ask if our results generalize here.
This seems to be an interesting question even for special cases like the bilinear
forms graph $H_q(n-k, k)$ (which is distance-regular)
where Theorem \ref{thm:sparsity} does not hold.

\paragraph*{Acknowledgements}
This research was supported by the National Natural Science Foundation of China (W2632001). This work was supported by Israel Science Foundation, Grant No.\ 507/24.

\end{document}